\documentclass[a4paper,11pt]{article}

\usepackage{amsmath,amsthm}
\usepackage{amssymb}
\usepackage{breqn}
\usepackage{enumerate}
\usepackage{graphicx}
\usepackage{bm}
\usepackage{bbm}
\usepackage[affil-it]{authblk}
\usepackage{tabu}
\usepackage{bold-extra}
\usepackage[hang,flushmargin]{footmisc}
\usepackage[driverfallback=dvipdfm]{hyperref}
\usepackage{mathtools}
\usepackage{relsize}
\usepackage{scalerel}
\usepackage{xcolor}
\usepackage{pagecolor}
\usepackage{titlesec}
\usepackage{apptools}
\usepackage{appendix}
\usepackage[mathx]{mathabx}
\usepackage{empheq}
\usepackage[most]{tcolorbox}

\newtcbox{\mymath}[1][]{%
    nobeforeafter, math upper, tcbox raise base,
    enhanced, colframe=blue!30!black,
    colback=blue!30, boxrule=1pt,
    #1}
\tcbset{highlight math style={boxsep=5mm,colback=darkgray!100}}

\DeclareFontFamily{U}{mathx}{}
\DeclareFontSubstitution{U}{mathx}{m}{n}
\DeclareFontShape{U}{mathx}{m}{n}{ <-> mathx10 }{}
\DeclareSymbolFont{mathx}{U}{mathx}{m}{n}

\newtheorem{theorem}{Theorem}
\newtheorem{corollary}[theorem]{Corollary}
\newtheorem{lemma}[theorem]{Lemma}
\newtheorem{proposition}[theorem]{Proposition}

\newtheorem{claim}[theorem]{Claim}
\newtheorem*{claim*}{Claim}

\theoremstyle{definition}
\newtheorem{defin}[theorem]{Definition}

\titleformat{\section}[hang]{\scshape\large\bfseries\filcenter}{\S\thesection}{4pt}{}
\titleformat{\subsection}[hang]{\scshape\bfseries}{\thesubsection.}{4pt}{}

\allowdisplaybreaks

\newcommand\id{\mathbbm{1}}	
\newcommand{\tss}[1]{\textsuperscript{#1}}
\newcommand{\on}[1]{
	\operatorname{#1}
}

\newcommand{\se}{
\mathsf{E} %^{\on{sym}}
}

\newcommand{\tightoverset}[2]{
  \mathop{#2}\limits^{\vbox to -.5ex{\kern-1.15ex\hbox{$#1$}\vss}}}

\newcommand\blfootnote[1]{%
  \begingroup
  \renewcommand\thefootnote{}\footnote{#1}%
  \addtocounter{footnote}{-1}%
  \endgroup
}

\newcommand{\een}{\mathcal{E}}

\renewenvironment{thebibliography}[1]
{
  \begin{oldthebibliography}{#1}
    \setlength{\itemsep}{0em  plus 0.3ex}
    \setlength{\parskip}{0em}
}
{
  \end{oldthebibliography}
}

\newcommand\ssk[1]{
	\substack{#1}
}

\newcommand\ex{\mathop{\mathbb{E}}}

\newcommand{\exx}{
  \mathop{
    \mathchoice{\vcenter{\hbox{\larger[4]$\mathbb{E}$}}}
               {\kern0pt\mathbb{E}}
               {\kern0pt\mathbb{E}}
               {\kern0pt\mathbb{E}}
  }\displaylimits
}

\makeatletter
\newcommand*\bcdot{\mathpalette\bigcdot@{0.5}}
\newcommand*\bigcdot@[2]{\mathbin{\vcenter{\hbox{\scalebox{#2}{$\m@th#1\bullet$}}}}}
\makeatother

\makeatletter
\def\blfootnote{\gdef\@thefnmark{}\@footnotetext}
\makeatother

\begin{document}

\begin{center}\Large\noindent{\bfseries{\scshape Structure of sets with tightly controlled energy}}\\[24pt]\normalsize\noindent{\scshape James Leng* and Luka Mili\'cevi\'c\tss{\dag}}
\end{center}
\blfootnote{\noindent*\ Stanford University\\
\phantom{*\ }Email: jleng01@stanford.edu\\
\noindent\dag\ Mathematical Institute of the Serbian Academy of Sciences and Arts\\\phantom{\dag\ }Email: luka.milicevic@turing.mi.sanu.ac.rs}

\footnotesize
\begin{changemargin}{1in}{1in}
\centerline{\sc{\textbf{Abstract}}}
\phantom{a}\hspace{12pt}~The energy of order $2r$ of a set $\Delta$ in an abelian group, denoted $\se_{2r}(\Delta)$, is the number of solutions to the equation $x_1 + x_2 + \dots + x_r = x_{r+1} + \dots + x_{2r}$ inside $\Delta$. In this paper, we work in finite vector spaces and study sets with tightly controlled energy in a relatively short range of orders, namely sets such that $K^{2r} \leq \se_{2r}(\Delta) \leq (CK)^{2r}$ for all $r \in [R, 2R]$. We show that such sets $\Delta$ have an intersection with a union $S + U$ of essentially dissociated cosets of a subspace $U$ of small dimension of size $|\Delta \cap (S + U)|$ comparable to the expected value, which is $\sqrt{|S|} K$. Previously, we studied a similar problem when the range of energy orders was much longer, giving a significantly stronger assumption and leading to a very restrictive structural result.\\
\phantom{a}\hspace{12pt}~We rely on entropic methods, in which we study additive properties of long sequnces of almost independent random variables. As applications, we derive new results in the inverse theory of Kelley-Meka $\mathsf{U}^{2,r}$ norm and a novel, efficient, variant of the asymmetric Balog–Szemer\'edi–Gowers theorem.
\end{changemargin}
\normalsize

\section{Introduction}
For a subset $\Delta$ of a finite abelian group $G$, we define its energy $\se_{2r}$ of order $2r$ as the number of \textit{additive $2r$-tuples} inside $\Delta$, namely $2r$-tuples $(x_1, x_2, \dots, x_{2r})$ such that $x_1 + \dots + x_r = x_{r+1} + \dots + x_{2r}$. This paper concerns the structure of sets $\Delta$ with \textit{tightly controlled higher order energies}, by which we mean that $\se_{2r}(\Delta)$ is very close to $K^{2r}$ for some value $K$ and a range of values of $r$.\\
\indent In our previous paper~\cite{inverseKM}, a connection between the inverse theory for a Kelley--Meka norm and sets with tightly controlled higher order energies was established. In particular, the following theorem is the main result underpinning the inverse theory.

\begin{theorem}\label{longtermstructureCombinatorial} Let $\varepsilon_0 = 10^{-5}$. Let $C, K$ be positive reals. Let $\Delta \subseteq G \setminus \{0\}$ be a symmetric set such that $K^{2r} \leq \se_{2r}(\Delta) \leq (CK)^{2r}$ for all $r \in [r_0, s_0]$ for some $s_0 \geq r_0 \, C^{100 \varepsilon_0^{-1}}$. Then there exist elements $a_1, \dots, a_m \in \Delta$, for $m \leq s_0$, such that $|\Delta \cap \langle a_1, \dots, a_m \rangle_{\{-1, 0,1\}}| \geq (C^{-1} /8)^{32} K$.
\end{theorem}

The main goal of this article is to explore such phenomena further. The inverse theory for a Kelley--Meka norm suggests that it is desirable to understand the structure of sets when the range of $r$ for which we have the energy control is much shorter. With that in mind we prove the following theorem. In the rest of the paper, we treat the case of finite vector spaces $G = \mathbb{F}_p^n$ for a fixed $p$ and for a subspace $U \leq G$, $\pi_U$ denotes the natural projection $\pi_U : G \to G/U$ given by $x \mapsto x + U$.

\begin{theorem}\label{thm:mainthm}
There exists an integer $R_0$ such that the following holds. Let $\Delta \subseteq G$ be a symmetric subset with $K^{2r} \le \mathsf{E}_{2r}(\Delta) \le (CK)^{2r}$ for all $r \in [R, 2R]$ with $R \ge R_0$. Then there exists a subspace $U \subseteq G$ with
$$\mathrm{dim}(U) \leq O(R\log|\Delta|)$$
a set $S$ with
$$|\Delta \cap (S + U)| \ge \frac{K\sqrt{|S|}}{T}$$
and 
\begin{equation}\mathsf{E}_4(\pi_U(S)) \leq T|S|^2\label{nearSidonConclusion}\end{equation}
where we take
\[T \leq (\log |\Delta|)^{O(1)}\, |\Delta|^{O(1/\log\log(R))} C^{O\left(\frac{R}{\exp(\sqrt{\log(R)})}\right)}.\]
\end{theorem}

Notably, we have $T \leq |\Delta|^{o(1)}C^{o(R)}$ so this theorem is nontrivial in the regime where $R\log(C) \leq O(\log|\Delta|)$.\\

Observe a qualitative difference in structural conclusions in Theorems~\ref{longtermstructureCombinatorial} and~\ref{thm:mainthm}. In finite vector spaces, Theorem~\ref{longtermstructureCombinatorial}, in which the range of orders is $[r_0, s_0]$, says that $\Delta$ has about $K$ elements in a subspace $U$ of dimension $s_0$. In the opposite direction, all sums of elements in $U$ remain in $U$, so we get a lower bound on energy of the shape
\begin{equation}\se_{2r}(\Delta) \geq |\Delta \cap U|^{2r}/|U| \geq \Big(\frac{|\Delta \cap U|}{2}\Big)^{2r},\label{eqn:basiclowerboundCalc}\end{equation}
when $r \geq \dim U$. This explains why very long ranges of $r$ forbid any additional additive structure in $\Delta$.\\
\indent On the other hand, due to shorter range of energy orders in Theorem~\ref{thm:mainthm}, we get more possibilities for the structure of $\Delta$. Here we show that such a set contains a piece of expected size inside a union of essentially dissociated cosets of a subspace $U$ of small dimension. As formally phrased in~\eqref{nearSidonConclusion}, we obtain a set of cosets $S + U$, such that $S$ itself is almost Sidon in the sense that it has only about $|S|^2$ additive quadruples modulo $U$. Running a similar calculation to~\eqref{eqn:basiclowerboundCalc} and, slightly oversimplifying the conclusion to $|\Delta \cap (s + U)| \geq K / \sqrt{|S|}$ for all $s \in S$, we get lower bounds on the energy
\[\se_{2r}(\Delta) \geq  \se_{2r}(\Delta \cap (S + U)) \geq \se_{2r}(\pi_U(S))\frac{(K/\sqrt{|S|})^{2r}}{|U|} \geq r!^2 |S|^r \frac{(K/\sqrt{|S|})^{2r}}{|U|} = \frac{r!^2 K^{2r}}{|U|},\]
where we used the trivial energy bound $\se_{2r}(S) \geq r!^2 |S|^r$. The term $r!^2$ grows superexponentially, and contradicts the tight energy assumption for very long ranges of orders, which is why conclusion in Theorem~\ref{longtermstructureCombinatorial} is much stronger.\\
\indent Let us also mention a structural result of Bateman and Katz~\cite{BatemanKatz1,BatemanKatz2} for additively non-smoothing sets $\Delta$, i.e. sets such that $\se_4(\Delta) \leq C|\Delta|^2\se_8(\Delta)$ (see also exposition and simplification of Bloom and Sisask in Section 9 of~\cite{BloomSisask}). Although there is a strong superficial similarity to our assumption, there are very important differences. The fact that our energy assumptions start only from a relatively large order implies that the sets can have large pieces in somewhat small subspaces (or union of their cosets), e.g. $K$ elements in a subspace of dimension $r$, rather than having tighter bounds akin to Freiman's theorem, with the subspace also being of size about $K$. On the other hand, the fact that we have a range of orders in our assumptions simplifies our situation in the sense that cosets of a single subspace explain the energy growth entirely. In the result of Bateman and Katz, to obtain the full structural description, one has to consider many subspaces as well.\\

The proof of the theorem above relies heavily on entropic methods. The following result is the entropic version of Theorem~\ref{thm:mainthm} and most of the work in the paper is devoted to its proof.

\begin{theorem}\label{thm:theoremenroute}
Let $\Delta$ satisfy the hypotheses of Theorem~\ref{thm:mainthm}. Then there exists a subspace $U$ with $\mathrm{dim}(U) = O(R\log|\Delta|)$ and a $\Delta$-valued random variable $Y$ such that 
\begin{equation}2H[Y] - H[\pi_U(Y)] \ge 2\log(K) - M\label{eqn:enrouteCondition}\end{equation}
where $M = O\Big(\frac{\log |\Delta|}{\log \log R} +2^{-\sqrt{\log R}} R \log C\Big)$.
\end{theorem}

The use of entropy in additive combinatorics stems from works of Ruzsa~\cite{Ruzsa} and Tao~\cite{TaoEntropy} and the entropy method in this context was further developed by Green, Manners and Tao~\cite{GMTentropy}, culminating in works of those authors together with Gowers in the resolution of Marton's conjecture~\cite{Marton1, Marton2}. These works influenced our approach and we indirectly rely on the resolution of Marton's conjecture via a furhter result of Cohen and Zakharov~\cite{CZ}. However, one important distinction with these works is that they primarily deal with independent random variables, using entropic version of Balog–Szemer\'edi–Gowers theorem to recover independence if it becomes sligthly impaired. The main source of difficulty in our paper is that we have to work with long sequences of almost independent random variables. The fact that we have many random variables means that a direct decoupling step aking to Balog–Szemer\'edi–Gowers theorem would be too costly for the final bounds.\\

\indent The expected structure $\Delta \cap (S + U)$ also motivates the particular choice of entropic expression $2H[Y] - H[\pi_U(Y)]$ in~\eqref{eqn:enrouteCondition} in Theorem~\ref{thm:theoremenroute}. Namely, suppose that $|\Delta \cap (s + U)| \approx L$ for each $s \in S$. The energy calculations from before suggest that $K \approx \sqrt{|S|} L$. If $Y$ is the random variable that recovers the piece $\Delta \cap (S + U)$ of the set in a single subsystem, then we have $H[Y] \approx \log(|S| L)$ and $H[\pi_U(Y)] \approx \log |S|$. Hence, the value of $2H[Y] - H[\pi_U(Y)]$ is about $\log(|S| L^2) \approx \log(K^2)$, as expected.\\

\subsection{Inverse theory}

We apply the new structural result on the sets with tightly controlled energy to deduce further results in the inverse theory. First one concerns the Kelley-Meka norm.

\begin{theorem}\label{inversetheoremu2rStrong}
    Suppose that a function $f : G \to \mathbb{R}$ satisfies $\|f\|_{\mathsf{U}^{2,r}} \geq \varepsilon$ and $\|f\|_{L^2} \leq K$ for some $\varepsilon > 0$ and $K \geq 1$. Then one of the following holds.
    \begin{itemize}
        \item[(i)] \textbf{(Norm growth)} We have $\|f\|_{\mathsf{U}^{2,s}} \geq 3$ for some $s \leq O(r^2 \log(\varepsilon^{-1} K))$.
        \item[(ii)] \textbf{(Subspace concentration)} There exists a subspace $V \leq G$ of codimension $O(r^2 \log(\varepsilon^{-1} K))$ such that
        \[\exx_{x \in V} |f \circ f(x)|^2 \geq \exp(-r \log r / \exp(\sqrt{\log r}))\,\, (\varepsilon /K)^{O(r/\log \log r)}.\]
    \end{itemize}
\end{theorem}

For the second one, we observe that in the case of multilinear form that counts arithmetic progressions of length 3, we may be even more efficient.

\begin{theorem}\label{inversetheoremRoth}
    Suppose that functions $f_0, f_1, f_2 : G \to \mathbb{R}$ satisfy $\|f_i\|_{L^1} \leq 1$, $\|f_i\|_{L^2} \leq K$ for $i \in [3]$ and
    \[\Big|\exx_{x,a} f_0(x) f_1(x + a)f_2(x + 2a) \Big| \geq \varepsilon\]
    for some $\varepsilon > 0$ and $K \geq 1$. Then one of the following holds.
    \begin{itemize}
         \item[(i)] \textbf{(Norm growth)} We have $\|f\|_{\mathsf{U}^{2,s}} \geq 3$ for some $s \leq O(r \log(\varepsilon^{-1} K))$.
        \item[(ii)] \textbf{(Subspace concentration)} There exists a subspace $V \leq G$ of codimension $O(r \log(\varepsilon^{-1} K))$ such that
        \[\exx_{x \in V} |f \circ f(x)|^2 \geq  K^{-O(1/\log \log r)}\,\Big(\frac{\varepsilon^{-1}}{r \log K}\Big)^{r/ \exp(\sqrt{\log r})}.\]
    \end{itemize}
\end{theorem}

The theorems above beat the bounds coming from the $\mathsf{U}^2$-inverse theorem, which would give a character $\chi$ such that $|\widehat{f}(\chi)| \geq (\varepsilon/K)^{O(r)}$ in the case of Theorem~\ref{inversetheoremu2rStrong}, and $|\widehat{f}(\chi)| \geq (\varepsilon/K)^{O(1)}$ in the case of Theorem~\ref{inversetheoremRoth}.

\subsection{Asymmetric Balog–Szemer\'edi–Gowers theorem}

Additive energy between two sets $A$ and $B$ in an ambient group $G$ is defined as
\[\mathsf{E}(A,B) = |\{(a, a', b, b') \in A \times A \times B \times B : a + b = a' + b'\}|.\]
Recall that asymmetric Balog–Szemer\'edi–Gowers theorem states the following.

\begin{theorem}[Theorem 2.35 in~\cite{TaoVuBook}]
    Suppose that $A$ and $B$ are two finite sets in an abelian group $G$ such that $\mathsf{E}(A, B) \geq c |A|^2|B|$. Write $L = |B|/|A|$ and let $\varepsilon > 0$. Then there exist an $O_\varepsilon(c^{-O_\varepsilon(1)}L^\varepsilon)$-approximate group $H \subseteq G$, an element $x \in G$ and a set $X \subseteq G$ of size $|X| \leq O_\varepsilon(c^{-O_\varepsilon(1)}L^\varepsilon |B|/|H|)$ such that $|A \cap (x + H)| \geq \Omega_\varepsilon(c^{O_\varepsilon(1)}L^{-\varepsilon} |A|)$ and $|B \cap (X + H)| \geq \Omega_\varepsilon(c^{O_\varepsilon(1)}L^{-\varepsilon} |B|)$.
\end{theorem}

Despite two sets $A$ and $B$ appearing above, the condition that $\mathsf{E}(A, B) \geq c |A|^2|B|$ is closely related to a statement about the higher energies of $A$. Proposition~\ref{absgenergycondineq} shows that $\mathsf{E}_{2r}(A)\geq (c/2)^r |A|^{2r}$ for reasonably small $r$. So, another viewpoint would be that asymmetric Balog–Szemer\'edi–Gowers theorem is mainly about the set $A$, and that the set $B$ is auxiliary. In particular, from that perspective, the theorem says that the smaller set, $A$, has a significant piece contained in a reasonably small approximate group. As a consequence of our methods, we may strengthen that interpretation as follows. 

\begin{theorem}\label{absgvariant}
    Suppose that $A$ and $B$ are two finite sets in $G = \mathbb{F}_p^n$ such that $\mathsf{E}(A, B) \geq c |A|^2|B|$. Then there exists a subspace $U$ of dimension $\dim U \leq (\log |B|)^{O(\log \log \log |B|)}$ and an element $x \in G$ such that $|A \cap (x + U)| \geq (c/2)^{O(\log \log |B|)}|A|$. 
\end{theorem}

The theorem therefore implies that there exists a subspace $U$, which is slightly larger than $|B|^{O(1)}$, such that $A$ density slightly smaller than $c^{O(1)}$ in a coset of $U$.\\
\indent We note that in~\cite{SchoenShkredov}, Schoen and Shkredov show that under assumptions of Theorem~\ref{absgvariant}, one can find a subspace $U$ of dimension at most $O(c^{-1} \log |B|)$ such that $\mathsf{E}(A, (B \cap U)) \geq 2^{-5}\mathsf{E}(A, B)$. We are primarily interested in the case when $\log c^{-1}$ is comparable to $(\log |A|)^{\Omega(1)}$ and $(\log |B|)^{\Omega(1)}$, in which case we get a roughly exponential improvement in the dimension bound.

\subsection{Proof overview}

To motivate the proof, we introduce a couple of entropic concepts (the relevant entropy theory is reviewed and developed in Subsection~\ref{subsec:entropy}). 
\begin{defin}
Let $Y$ and $Z$ be $G$-valued random variables. We define \textit{entropic growth of $Y$ with respect to $Z$} as the quantity $\Gamma[Y; Z] = H[Y + Z] - H[Z]$.    
\end{defin}
We also need an entropic definition of higher order energy, which will be treated in more detail in Subsection~\ref{subsec:energylemmas}.
\begin{defin}
For a sequence of $G$-valued random variables $X_1, \dots, X_r$, we define its \textit{entropic energy} as $\mathcal{E}(X_1, \dots, X_r) = 2H[X_1, \dots, X_r] - H[X_1 + \dots + X_r]$.     
\end{defin}

The proof of Theorem~\ref{thm:theoremenroute} has the following structure:

\begin{itemize}
    \item[\textbf{Step 1.}] \textit{Construction of initial sequence of random variables -- passing to a single subsystem.} Recall from the discussion of Theorem~\ref{thm:mainthm} that we expect that $\Delta$ has about the right number of elements with $S + U$, for some subspace $U$ and essentially dissociated set $S$. We refer to $S+U$ as a coset subsystem. It might happen that $\Delta$ is a union of many such intersections with coset subsystems for unrelated subspaces. The goal of this step is to pass to single coset subsystem. 
    
    \phantom{a}\hspace{12pt} A similar setting has been well-studied in sets with nearly maximal $E_4$ energy \cite{TaoVuBook}. Our proofs, however, differ significantly from the classical proofs of this setting in that we opt to proceed via the entropic perspective as introduced by Tao \cite{TaoEntropy}. 
    
    \phantom{a}\hspace{12pt}Let us suppose for a moment that we found the piece $\Delta' = \Delta \cap (S + U)$ that we want. Additive $2r$-tuples in $\Delta'$ typically hit $r$ different cosets of $S + U$, each of them twice. What makes things difficult here is that proportion of additive $2r$-tuples $(x_1, \dots, x_{2r})$ such that first half $(x_1, \dots, x_r)$ meets $m$ different cosets is significant for any $m \in [r/2, r]$. However, the case when $m = r$ has a nice probabilistic interpretation, namely, if we take $(X_1, \dots, X_{2r})$ uniformly at random from additive $2r$-tuples in $\Delta'$ such that $X_1, \dots, X_r$ belong to different cosets of $U$, then $X_1, \dots, X_r$ are almost independent. Moreover, their entropic energy $\mathcal{E}(X_1, \dots, X_r)$ is about $\log \se_{2r}(\Delta)$.\\ 
    \phantom{a}\hspace{12pt}In this step, we find such random variables. Namely, we construct $\Delta$-valued random variables $X_1, \dots, X_r$ which are almost independent, in the sense that $\sum_{i \in [r]} H[X_i] - H[X_1, \dots, X_r]$ is rather small, and which retain most of energy of $\Delta$, meaning that $\mathcal{E}(X_1, \dots, X_r)$ is $\log \se_{2r}(\Delta) \approx 2r \log K$ up to small losses. Additionally, due to requirements of the next step, we ensure that $X_1, \dots, X_r$ are \textit{exchangeable}, meaning that they posses symmetry in their distribution.
    
    \item[\textbf{Step 2.}] \textit{Finding an almost independent pair of random variables with expected entropic growth.} In this step, from the sequence $X_1, \dots, X_r$, we obtain almost independent random variables $Y$, taking values in $\Delta$, and $Z$, taking values in $G$, such that they satisfy $2H[Y] - (H[Y + Z] - H[Z]) \gtrsim 2\log(K)$. This is quite close to condition~\eqref{eqn:enrouteCondition} in Theorem~\ref{thm:theoremenroute}. Namely, as we shall see later in the proof, entropic growth condition $H[Y + Z] - H[Z] \leq k$ is closely related to having a subspace $U$ of small dimension such that $H[\pi_U(Y)] \leq O(k)$.
    
    \phantom{a}\hspace{12pt}To make the argument work, the exchangeability of random the variables $X_1, \dots, X_r$ is essential, as it allows us to work with almost independence very efficiently. We shall say more about this before the proof of Proposition~\ref{prop:independencetoasymmetricbsg}.
    
    \item[\textbf{Step 3.}] \textit{Independence argument.} We derive a slight generalization of Madiman's inequality and use it to show that from almost independent random variables $X$ and $Y$ with small entropic growth $m = H[X + Y] - H[Y]$ we may construct independent variables $X'_1, \dots, X'_s$ whose sum has entropy about $sm$. Thus, we get independent random variables with control over their \textit{long term growth}.
    
    \item[\textbf{Step 4.}] \textit{Long term growth control by subspace.} Finally, we bootstrap a result of Cohen and Zakharov to show that long term growth of the sequence above is explained by control of random variables $X_i'$ by a single subspace $U$, meaning that $\pi_U(X'_i) \leq O(m)$. Combining all the conclusions so far, we deduce Theorem~\ref{thm:theoremenroute}. 
\end{itemize}

Let us remark that the argument might look slightly back and forth due to sometimes having a perspective of a long sequence of closely-related random variables and sometimes considering pairs of random variables which have asymmetry in their roles. However, in our setting, these perspectives are almost equivalent, which may be compared to the relationship between asymmetric Balog-Szemer\'edi-Gowers condition and very large higher order energy (see Section~\ref{sec:absgvariant}).\\

\noindent\textbf{Paper organization.} In Section~\ref{sec:conventions} we set up the notation, recall the necessary background on entropy methods and derive a few basic notions. In Section~\ref{sec:combinatorialstatement} we deduce Theorem~\ref{thm:mainthm} from its entropic counterpart, Theorem~\ref{thm:theoremenroute}. The following four sections~\ref{sec:singlesubsystem}--\ref{sec:finalstep} correspond to the four steps outlined above, culminating in the proof of Theorem~\ref{thm:theoremenroute}. Final two sections are devoted to applications. Section~\ref{sec:inversetheory} concerns the inverse theory for Kelley-Meka norms and for the multilinear form which counts arithmetic progressions of length 3 and Section~\ref{sec:absgvariant} is devoted to an efficient version of asymmetric Balog-Szemer\'edi-Gowers theorem.\\

\noindent\textbf{Acknowledgements.} L. M. was supported by the Ministry of Science, Technological Development and Innovation of the Republic of Serbia through the Mathematical Institute of the Serbian Academy of Sciences and Arts, and by the Science Fund of the Republic of Serbia, Grant No.\ 11143, \textit{Approximate Algebraic Structures of Higher Order: Theory, Quantitative Aspects and Applications} - A-PLUS. \\

\noindent\textbf{AI use statement.} The first-named author used Gemini 3.1 Pro to construct counterexamples to various arguments earlier in this project. Those arguments are sufficiently old that nothing resembling them appear in this current document.

\section{Notation, conventions and entropy methods}\label{sec:conventions}

We rely heavily on entropic methods. Here we recall basic theory and give the main definitions. The next subsection consists of basic facts about entropy, as well as of systematic treatment of conditionally independent trials in entropic additive combinatorics, introduced by Tao in~\cite{TaoEntropy}, which may be thought of as entropic analogue of applying the Cauchy-Schwarz (or H\"older) inequality in classical additive combinatorics. Previously, conditionally independent trials were used for a bounded number of variables in entropic variants~\cite{Marton1, TaoEntropy} of Balog-Szemer\'edi-Gowers theorem. Having many variables requires us to treat conditionally independent trials slightly more carefully.

\subsection{Entropy methods}
\label{subsec:entropy}
\indent We only consider finite probability spaces, meaning that we have a finite ground set $\mathcal{G}$, with atomic probabilities $p_x \geq 0$ for $x \in \mathcal{G}$ with $\sum_{x \in \mathcal{G}} p_x = 1$. A random variable is just a map on $\mathcal{G}$, but we may think of it as a partition of $\mathcal{G}$ with a value assigned to each set in the partition.\\
\indent For a random variable $X$ taking values in a finite set $A$, with $p_a = \mathbb{P}(X = a)$ for $a \in A$, we define its \textit{(Shannon) entropy} $H[X]$ as 
\[H[X] = \sum_{a \in A} p_a  \log p_a^{-1}.\]
We write $\on{range} X$ for the set of values taken by $X$.\\
\indent For two random variables $X$ and $Y$, we define \textit{the conditional entropy} $H[X|Y]$ by the formula
\[H[X|Y] = \sum_{y \in \on{range} Y} \mathbb{P}(Y = y) H[X|Y = y].\]

The \textit{chain rule} for entropy is the relationship $H[X, Y] = H[X|Y] + H[Y]$.\\

We say that a random variable $Z$ \textit{determines} another random variable $W$ if $W = f(Z)$ for some function $f : \on{range}Z \to \on{range} W$. We state the submodularity property.

\begin{lemma}[Submodularity]
    Suppose that $X, Y, Z$ and $W$ are random variables such that $X$ and $Y$ individually determine $Z$ and that $(X,Y)$ determines $W$. Then
    \[H[X] + H[Y] \geq H[Z] + H[W].\]
\end{lemma}

Here are a few more basic inequalities that we shall use in the paper.

\begin{lemma}[Basic entropy calculus]
    Let $X, Y, Z$ be random variables, let $f, g$ be functions. Then
    \begin{itemize}
        \item[\textbf{(i)}] $H[f(X)|Y] \leq H[X|Y] \leq H[X|g(Y)]$, and,
        \item[\textbf{(ii)}] $H[X, Y|Z] \leq H[X|Z] + H[Y|Z].$
    \end{itemize}
\end{lemma}

\begin{proof}
    \textit{Proof of \textbf{(i)}.} We have $H[X|Y] - H[f(x)|Y] = H[X, Y] - H[f(X), Y] = H[X|f(X), Y] \geq 0$. Secondly, 
    \[H[X|g(Y)] - H[X|Y] = H[X, g(Y)] + H[Y] - H[X, Y] - H[g(Y)] \geq 0,\]
    by submodularity.\\
    \textit{Proof of \textbf{(ii)}.} We have $H[X|Z] + H[Y|Z] - H[X, Y|Z] = H[X, Z] + H[Y,Z] - H[X, Y, Z] - H[Z]$,
    by submodularity.
\end{proof}

Here is an abstract definition of the conditionally independent trial.

\begin{theorem}
    Let $(\mathcal{G}, p)$ be a finite probability space with random variables $X, Y, Z_1, Z_2, \dots$. Then there exists another finite probability space $(\mathcal{G}', p')$ with random variables $X', Y', Z'_1, Z'_2, \dots$ and $W$ such that:
    \begin{itemize}
        \item (\textbf{Isomorphism}) $(X, Y, Z_1, Z_2, \dots) \sim (X', Y', Z'_1, Z'_2, \dots)$,
        \item (\textbf{Distribution}) for all $x \in \on{Im}X, y \in \on{Im} Y$ we have $\mathbb{P}(X' = x, Y' = y) = \mathbb{P}(W = x, Y' = y)$,
        \item (\textbf{Relative independence}) for any $I$, we have $H[W, (Z'_i)_{i \in I}|Y'] = H[W|Y'] + H[(Z'_i)_{i \in I}|Y']$.
    \end{itemize}
    
\end{theorem}

We call $W$ an \textit{independent trial of $X$ conditional on $Y$}, which we abbreviate to \textit{IT of $X|Y$}.

\begin{proof}
    Without loss of generality, $\mathcal{G} = [n]$ and write $p_1, \dots, p_n$ for its atomic probabilities. Let $x_1, \dots, x_r$ be the values attained by $X$. Define $\mathcal{G}' = [n] \times [r]$ with atomic probabilities $p'_{a, i} = p_a \mathbb{P}(X = x_i|Y = y)$ when $a \in Y^{-1}(y)$. These add up to 1
    \begin{align*}
    \sum_{a \in [n], i \in [r]} p'_{a, i} = &\sum_{a \in [n], i \in [r]}  p_a \mathbb{P}(X = x_i|Y = Y(a)) = \sum_{i \in [r], y \in \on{Im} Y}\Big( \sum_{a \in [n]: Y(a) = y}p_a\Big) \mathbb{P}(X = x_i|Y = y)\\
    = &\sum_{i \in [r], y \in \on{Im} Y} \mathbb{P}(Y = y) \mathbb{P}(X = x_i|Y = y) = \sum_{i \in [r], y \in \on{Im} Y}\mathbb{P}(X = x_i, Y = y) = 1.\end{align*}
    For each random variable $R$ among $X, Y, Z_1, \dots$ define new random variable $R'$ by sending the set $A \times [r]$ to value $v$ if $A = R^{-1}(v)$ in the initial probability space. To check the isomorphism property, let $x, y, z_1, \dots$ be values of the given random variables. Let $A \subseteq [n]$ be the set of atoms where this holds. Then the probability of $X' = x, Y' = y, Z'_1 = z_1, \dots$ is the sum 
    \[\sum_{a \in A, i \in [r]} p'_{a, i} = \sum_{a \in A}  p_a \Big(\sum_{i \in [r]} \mathbb{P}(X = x_i|Y = Y(a))\Big) = \sum_{a \in A} p_a,\]
    which is the probability of $X = x, Y=  y, Z_1 = z_1, \dots$.\\
    \indent The random variable $W$ is defined by putting value $x_i$ on $[n] \times \{i\}$. To see the distribution property, the probability $\mathbb{P}(W = x_i, Y' = y)$ is the sum of $p'_{a, i}$ over $a \in Y^{-1}(y)$. But this is $\mathbb{P}(X = x_i|Y = y) \sum_{Y(a) = y} p_a = \mathbb{P}(X = x_i|Y = y) \mathbb{P}(Y = y) = \mathbb{P}(X = x_i, Y = y)$, as desired.\\
    \indent Finally, to see the relative independence, let $A = Y^{-1}(y)$ and let $E \subseteq A \times [r]$ be any event generated by $X', Z'_1, \dots, Z_'r$ and $Y' = y$. Then $E$ has the form $E = E' \times [r]$ for some $E' \subseteq A$. Its probability is $\Big(\sum_{a \in E'} p _a\Big) \Big(\sum_{i \in [r]}\mathbb{P}(X = x_i|Y = y)\Big) = \Big(\sum_{a \in E'} p _a\Big)$. The probability of $E \cap (W = x_i)$ is simply the probability of $E' \times \{i\}$, which is $\mathbb{P}(X = x_i|Y = y) \Big(\sum_{a \in E'} p _a\Big)$. But, the probability of $W = x_i|Y' = y$ is precisely $\mathbb{P}(X = x_i|Y = y) = \mathbb{P}(W = x_i|Y' = y)$, as required.
\end{proof}

In practice, we will not mention the underlying probability space. We shall only think about the random variables and distinguish between those random variables that are present before some conditionally independent trial and those that are arising afterwards. Using the isomorphism property, we shall abuse the notation and not introduce new copies of old variables. For example, we shall simply say that $X'$ is IT $X|Y$ and then use the fact that, conditioned on $Y$, $X'$ is independent from all old variables.

\begin{proposition}[Properties of IT]\label{itprops}
    Let $X, Y, Z, W$ be random variables in a probability space. Let $X'$ be IT of $X|Y$. Let $f, g$ be functions and let $\phi$ be a homomorphism. Then
    \begin{itemize}
        \item[\textbf{(i)}] $H[f(X', Y)] = H[f(X, Y)]$.
        \item[\textbf{(ii)}] $H[f(X'), g(Z)|Y, W] = H[f(X)|Y, W] + H[g(Z)|Y, W]$. 
        % \item[\textbf{(iii)}] (\textbf{Fibring lemma}) We have
        % \begin{align*}H[X - X'|Y, Z] \geq H[\phi(X) - \phi(X')|Y, Z] + H[X - X'|\phi(X), \phi(X') , Y, Z]\end{align*}
        % and
        % \begin{align*}H[X - X'|&Y, Z] - \frac{1}{2}H[X|Y,Z] -  \frac{1}{2}H[X'|Y,Z] \\
        %  \geq &H[\phi(X) - \phi(X')|Y, Z] - \frac{1}{2}H[\phi(X) | Y, Z] - \frac{1}{2}H[\phi(X') | Y, Z] \\
        % &\hspace{2cm}+ H[X - X'|\phi(X), \phi(X') , Y, Z] - \frac{1}{2}H[X| \phi(X), Y, Z]- \frac{1}{2}H[X'| \phi(X'), Y, Z].
        %\end{align*}
    \end{itemize}
\end{proposition}

\noindent\textbf{Remark.} Conclusion \textbf{(i)} is a variant of distributional equivalence and \textbf{(ii)} says that conditional independence is decreasing in argument and increasing in conditionality.\\
% Observe also in \textbf{(iii)} that
% \[H[X| \phi(X), Y, Z] =  H[X| \phi(X), \phi(X'), Y, Z]\text{ and }H[X'| \phi(X'), Y, Z] =  H[X| \phi(X), \phi(X'), Y, Z],\]
% but that $H[X'|Y,Z]$ is not necessarily equal to $H[X|Y,Z]$: namely if $Z = X$, then $H[X | Y, Z] = 0$, but $H[X'|Y, Z] =$ $H[X'|Y,X] = $ $H[X, X', Y] - H[X, Y] = $ $H[X, Y] - H[Y] = $ $H[X|Y]$.

\begin{proof} \textbf{Proof of (i).} Since $\mathbb{P}(X' = x, Y= y) = \mathbb{P}(X = x, Y= y)$, we have $\mathbb{P}(f(X', Y) = v) = \mathbb{P}(f(X, Y) = v)$, so we get equality of entropies.\\
\textbf{Proof of (ii).} We will show that for each $y, w$, the random variables $(X'|Y = y, W = w)$ and $(Z|Y = y, W = w)$ are independent. Then so are compositions with functions. The former claim is equivalent to $H[X', Z|Y, W] = H[X'|Y, W] + H[Z|Y, W]$. Note firstly that
\[H[X'|Y, W] = H[X', W|Y] - H[W|Y] = H[X'|Y].\]
Next, we have
\begin{align*}H[X', Z|Y, W] = &H[X', Z, W|Y] - H[W|Y]\\
= &H[X'|Y] + H[Z, W|Y] - H[W|Y] = H[X'|Y, W] + H[Z|Y, W].\qedhere\end{align*}
% \textbf{Proof of (iii).} Note that $H[X|Y,Z] = H[X, \phi(X)|Y, Z] = H[X|\phi(X), Y, X] + H[\phi(X)|Y, Z]$ and the same holds with $X'$ in place of $X$. Hence, it remains to show
% \[H[X - X'|Y, Z] \geq H[\phi(X) - \phi(X')|Y, Z] + H[X - X'|\phi(X), \phi(X') , Y, Z].\]

% But we have $H[X - X'|Y, Z] = H[X - X', \phi(X - X')|Y, Z] = H[X - X' | \phi(X) - \phi(X'), Y, Z] + H[\phi(X) - \phi(X')|Y, Z]$. The inequality follows from
% \[H[X - X' | \phi(X) - \phi(X'), Y, Z] \geq H[X - X' | \phi(X), \phi(X'), Y, Z].\qedhere\]
\end{proof}

\begin{proposition}[IT and conditioning]\label{itcondit}
    Let $X'$ be IT of $X|Y,Z$. Then for all $z \in \on{Im} Z$ we have that $(X'|Z= z)$ is IT of $(X|Z = z) |(Y|Z = z)$.
\end{proposition}

\noindent\textbf{Remark.} This proposition allow us deduction of conditional variants of entropic inequalities.

\begin{proof}
    IT means that, when conditioned on $(Y|Z = z)$, the variable $(X'|Z= z)$ has the same distribution as $(X|Z = z)$ as is independent from other variables present in the former $\sigma$-algebra, which is a partition of $Z = z$. To check these, we have $\mathbb{P}(X' = x, Y = y, Z= z) = \mathbb{P}(X = x, Y = y, Z = z)$, so the distribution property holds. For the conditional independence, we have
    \[H[X', W|Y, Z] = H[X'|Y,Z] + H[W|Y,Z]\]
    for any variable $W$ in the former probability space. Thus, 
    \[0 = \sum_{y,z} \mathbb{P}(Y = y, Z = z) \Big(H[X'|Y=y,Z = z] + H[W|Y=y,Z = z] - H[X', W|Y = y, Z = z]\Big).\]
    But for any random variable $R$
    \begin{align*}H[(R|Z &= z)|(Y|Z =z)] = H[(R|Z = z), (Y|Z =z)] - H[Y|Z=z] \\
    = &\sum_{r,y} \mathbb{P}(R = r, Y = y|Z=z) \Big(\log \mathbb{P}(R = r, Y = y| Z=z)^{-1} - \log \mathbb{P}(Y = y| Z=z)^{-1}\Big) \\
    = &\sum_y \mathbb{P}(Y = y| Z = z) H[R|Y = y, Z = z].\end{align*}
    Hence we have $H[(X'|Z =z), (W|Z=z)| (Y|Z=z)] = H[(X'|Z =z)| (Y|Z=z)] + H[(W|Z =z)| (Y|Z=z)]$ for all $z \in \on{Im} Z$, proving conditional independence.
\end{proof}

\begin{proposition}[Conditioning and entropy]
    Let $X, Y, Z, W$ be random variables. Then 
    \begin{align*}
        \sum_{w} \mathbb{P}(W = w) H[(X | W = w)] =& H[X|W],\\
        \sum_{w} \mathbb{P}(W = w) H[(X | W = w)|(Y | W = w)] =& H[X|Y,W],\\
        \sum_{w} \mathbb{P}(W = w) I[(X | W = w) : (Y|W = w)] =& I[X:Y|W],\\
        \sum_{w} \mathbb{P}(W = w) I[(X | W = w) : (Y|W = w)|(Z|W=w)] =& I[X:Y|Z,W].
    \end{align*}
\end{proposition}

\noindent\textbf{Remark.} Note that $H[\cdot]$ is a special case of $H[\cdot|\cdot]$. Namely, we may take constant random variable $C$ and then $H[X] = H[X, C] = H[X,C] - H[C] = H[X|C]$. Same holds for $I[\cdot:\cdot]$ and $I[\cdot:\cdot|\cdot]$.

\begin{proof}
    Note that 
    \begin{align*}\sum_{w} \mathbb{P}(W = w) H[(X | W = w)] =& \sum_w  \mathbb{P}(W = w) \Big(\sum_x \mathbb{P}(X = x|W=w) \log \mathbb{P}(X = x|W=w)^{-1} \Big)\\
    =& \sum_{x,w} \mathbb{P}(X = x, W=w) \Big(\log \mathbb{P}(X = x, W=w)^{-1} - \log \mathbb{P}(W=w)\Big) \\
    =& H[X, W] - H[W] = H[X|W].\end{align*}
    Further, 
    \begin{align*}\sum_{w} \mathbb{P}(W = w) H[(X | W = w)|(Y | W = w)] = &\sum_{w} \mathbb{P}(W = w) \Big(H[(X, Y) | W = w] - H[(Y | W = w)]\Big)\\
    = &H[X, Y|W] - H[Y|W] = H[X|Y, W].\end{align*}
    For the mutual information, we have
    \begin{align*}
        \sum_{w} \mathbb{P}(W = w) I[(X | W = w)& : (Y|W = w)] \\
        = & \sum_{w} \mathbb{P}(W = w) \Big(H[X|W = w] + H[Y|W=w] - H[X, Y| W= w]\Big)\\
        = & H[X|W] + H[Y|W] - H[X, Y|W] = I[X : Y |W]
    \end{align*}
    and
    \begin{align*}
        &\sum_{w} \mathbb{P}(W = w) I[(X | W = w) : (Y|W = w)|(Z|W=w)] \\
        &\hspace{1cm}=\sum_{w} \mathbb{P}(W = w) \Big(H[(X | W = w) | (Z|W=w)] + H[(Y | W = w) | (Z|W=w)] \\
        &\hspace{10cm}- H[(X, Y | W = w) | (Z|W=w)]\Big)\\
        &\hspace{1cm}= H[X|Z, W] + H[Y|Z,W] - H[X, Y| Z, W] = I[X : Y | Z,W].\qedhere
    \end{align*}
\end{proof}

\subsection{Additional notation}

Although we primarily work in $G$ with the normalized counting measure, we sometimes use averaging notation $\ex_{x \in X}$ as a shorthand for $\frac{1}{|X|} \sum_{x \in X}$. We work in $G = \mathbb{F}_p^n$, equipped with dot product $x \cdot y = \sum_{ i \in [n]} x_iy_i$. This allows definitions of Fourier transform of a function $f : G \to \mathbb{C}$ as $\hat{f}(x) = \ex_{y \in G}f(y)\exp(-2 \pi i x \cdot y /p)$ and the inverse Fourier transform $\check{f}(y) = \sum_{x \in G} f(x)\exp(2 \pi i x \cdot y /p)$. We write $\ast$ for the convolution $f \ast g(x) = \sum_{y \in G} f(x - y)g(y)$. For iterated convolution, we write
\[f^{(r)} = \underbrace{f \ast \dots \ast f}_r.\]
\indent To simplify sequence notation, we write $X_I$ for $(X_i)_{i \in I}$. If it is a sequence of $G$-valued random variables, we write $\sum X_I$ as a shorthand for the random variable $\sum_{i \in I} X_i$. For a set $\Delta \subseteq G$, we define its entropic energy of order $2r$ as $\mathcal{E}_{2r}(\Delta) = \log(\se_{2r}(\Delta))$. For a sequence of $G$-valued random variables, we define its \textit{entropic energy} as $\mathcal{E}(X_I) = 2H[X_I] - H[\sum X_I]$.

\subsection{Energy lemmas}\label{subsec:energylemmas}

In this subsection we record some basic properties of entropic energy. Note first of all that $\mathcal{E}_{2r}(\Delta)$, being $\log(\se_{2r}(\Delta))$, equals entropy of the random variable $X_{[2r]}$ which ranges uniformly over all additive $2r$-tuples in $\Delta$. In particular, if $Y_{[2r]}$ another distribution over additive $2r$-tuples in $\Delta$, we have $H[Y_{[2r]}] \leq \mathcal{E}_{2r}(\Delta)$.\\
\indent The first lemma states that entropic energy grows superlinearly.

\begin{lemma}\label{energygrowthtrivial}
    For integers $1 \leq s \leq r$ we have $\se_{2s}(\Delta) \leq \se_{2r}(\Delta)^{s/r}$, and thus $\mathcal{E}_{2s} \le \frac{s}{r}\mathcal{E}_{2r}$. More generally, for integers $1 \leq t \leq s \leq r$, we have $\se_{2s}(\Delta)^{1/s} \leq \se_{2t}(\Delta)^{(1-\theta)/t} \se_{2r}(\Delta)^{\theta/r}$ for $\theta \in [0,1]$ such that $\frac{1}{s} = \frac{1-\theta}{t} + \frac{\theta}{r}$, and thus $\frac{1}{s}\mathcal{E}_{2s} \le (1 - \theta) \frac{1}{t}\mathcal{E}_{2t} + \theta\frac{1}{r}\mathcal{E}_{2r}$.
\end{lemma}

\begin{proof}
    The inverse Fourier transform gives us the following identity
    \[\se_{2r}(\Delta) = \sum_{x \in G} \id_\Delta^{(r)}(x)^2 = \exx_{a \in G} |\widecheck{\id_\Delta}(a)|^{2r} = \|\widecheck{\id_\Delta}\|_{L^{2r}}^{2r}.\]

    The claim follows from monotonicity of $L^p$ norms.\\

    For the second claim, we use log-convexity of $L^p$ norms, namely
    \[\|\widecheck{\id_\Delta}\|_{L^{2s}} \leq \|\widecheck{\id_\Delta}\|_{L^{2t}}\|^\theta\widecheck{\id_\Delta}\|_{L^{2r}}^{1-\theta}.\qedhere\]
\end{proof}

The next lemma bounds the entropic energy of a sequence of $\Delta$-valued random variables.

\begin{lemma}
Let $X_{[r]}$ be an $r$-tuple of $\Delta$-valued random variables. Then $\mathcal{E}(X_{[r]}) \le \mathcal{E}_{2r}$.
\end{lemma}

\begin{proof}
Let $X_{[r+1, 2r]}$ be an independent trial of $X_{[r]}$ conditioned on $\sum X_{[r]}$. Then we have that $\sum X_{[r]} = \sum X_{[r + 1, 2r]}$, so $X_{[2r]}$ is a distribution over additive $2r$-tuples in $\Delta$ so $\een(X_{[r]}) = H[X_{[2r]}] \le \mathcal{E}_{2r}$, as desired.
\end{proof}

We also need a lemma that relates entropic energy of a subsequence to that of the the whole sequence.

\begin{lemma}\label{lem:comparedsmaller}
Let $X_{[r]}$ be an $r$-tuple of $\Delta$-valued random variables for a symmetric set $\Delta$. Then for $1 \le s \le r$, we have the inequality
\[\mathcal{E}(X_{[s]}) \ge 2\mathcal{E}(X_{[r]}) - \mathcal{E}_{4r - 2s}.\]
\end{lemma}

\begin{proof}
        Let $X_{[r+1, 2r]}$ be an independent trial of $X_{[r]}$ conditioned on $\sum X_{[r]}$. Then we have that $\sum X_{[r]} = \sum X_{[r + 1, 2r]}$ and $\een(X_{[r]}) = H[X_{[2r]}]$. Thus,
        \[\mathcal{E}(X_{[r]}) = H[X_{[2r]}] = H\Big[X_{[2r]}, \sum X_{[s]}\Big] = H\Big[X_{[2r]}  | \sum X_{[s]}\Big] + H\Big[\sum X_{[s]}\Big].\]

        Using inequality $H\Big[X_{[2r]}  | \sum X_{[s]}\Big]  \leq H\Big[X_{[s]} \Big| \sum X_{[s]}\Big] + H\Big[X_{[s+1, 2r]}  | \sum X_{[s]}\Big]$ and splitting the term $H\Big[\sum X_{[s]}\Big]$ into two halves
        \[\mathcal{E}(X_{[r]}) \leq H\Big[X_{[s]} \Big| \sum X_{[s]}\Big] + \frac{1}{2}H\Big[\sum X_{[s]}\Big] + H[X_{[s+1, 2r]}  | \sum X_{[s]}] + \frac{1}{2}H\Big[\sum X_{[s]}\Big].\] 

        Using the identity $\sum X_{[s]} = \sum X_{[r+1, 2r]} - \sum X_{[s+1, r]}$, the right-hand-side can be organized as
        \begin{align*} & \Big(H[X_{[s]}] - \frac{1}{2}H\Big[\sum X_{[s]}\Big]\Big) \\
        &\hspace{2cm}+ H\Big[X_{[s+1, 2r]}  \Big| \sum X_{[s+1, r]} - \sum X_{[r+1, 2r]}\Big] + \frac{1}{2}H\Big[ \sum X_{[s+1, r]} - \sum X_{[r+1, 2r]}\Big].\end{align*}

        Note that $\Delta$ is symmetric, so $(X_{[s+1, r]}, -X_{[r+1, 2r]})$ is also $\Delta$-valued, and, since the map on $G^{[s+1,2r]}$ given by $x_{[s+1, 2r]} \mapsto (x_{[s+1, r]}, -x_{[r+1, 2r]})$ is a bijection, we have 
        \begin{align*}&H\Big[X_{[s+1, 2r]}  \Big| \sum X_{[s+1, r]} - \sum X_{[r+1, 2r]}\Big] + \frac{1}{2}H\Big[ \sum X_{[s+1, r]} - \sum X_{[r+1, 2r]}\Big] \\
        &\hspace{1cm}= H\Big[X_{[s+1, r]}, -X_{[r+1, 2r]}  \Big| \sum X_{[s+1, r]} - \sum X_{[r+1, 2r]}\Big]+ \frac{1}{2}H\Big[ \sum X_{[s+1, r]} - \sum X_{[r+1, 2r]}\Big] \\
        &\hspace{1cm}= \frac{1}{2}\mathcal{E}(X_{[s+1, r]}, -X_{[r+1, 2r]}) \leq \frac{1}{2}\mathcal{E}_{4r-2s}.\end{align*}

        Hence, the inequalities above give
        \[\mathcal{E}(X_{[r]})  \leq \frac{1}{2}\mathcal{E}(X_{[s]}) +  \frac{1}{2}\mathcal{E}_{4r-2s}.\qedhere\]
\end{proof}

\section{Deducing combinatorial statement}\label{sec:combinatorialstatement}

In this section, show that Theorem~\ref{thm:theoremenroute} implies Theorem~\ref{thm:mainthm}.

\begin{proof}[Proof of Theorem~\ref{thm:mainthm}]
    We begin the proof by applying Theorem~\ref{thm:theoremenroute} to the set $\Delta$. Thus, there exists a subspace $U$ with $\mathrm{dim}(U) \ll R\log|\Delta|$ and a $\Delta$-valued random variable $Y$ such that 
    \begin{equation}\label{entropytocombinatorics}2H[Y] - H[\pi_U(Y)] \ge 2\log(K) - M\end{equation}
    where $M \leq O\Big(\frac{\log|\Delta|}{\log\log(R)}\Big) + \exp\Big(-\Omega(\sqrt{\log(R)})\Big) R\log(C)$.\\

    The following claim allows us to deduce the combinatorial conclusion.

\begin{claim}We have
\[2H[Y] - H[\pi_U(Y)] \le \log \Big(\sum_{t+U \in G/U} |\Delta \cap (t + U)|^2\Big).\]
\end{claim}

\begin{proof}
By the chain rule for entropy, we have
$$2H[Y] - H[\pi_U(Y)] = H[\pi_U(Y)] + 2H[Y|\pi_U(Y)]$$
Since the random variable $(Y| \pi_U(Y) = t+ U)$ takes values inside $\Delta \cap (t + U)$, we have $H[Y| \pi_U(Y) = t+ U] \le \log|\Delta \cap (t + U)|$. Hence

\[H[Y|\pi_U(Y)] \le \sum_{t+U\in G/U} \mathbb{P}(\pi_U(Y) = t+U)\log|\Delta \cap (U + c)|.\]

Let $p_{t+U} = \mathbb{P}(\pi_U(Y) = t+U)$. Thus, substituting this in and using the entropy formula, we have

\begin{align*}2H[Y] - H[\pi_U(Y)] = &H[\pi_U(Y)] + 2H[Y|\pi_U(Y)] \le \sum_{t+U \in G/U} p_{t+U} \log(1/p_{t+U}) + p_{t+U} \log(|\Delta \cap (t+U)|^2)\\
= &\sum_{t+U\in G/U} p_{t+U} \log\Big(\frac{|\Delta \cap (t+U)|^2}{p_{t+U}}\Big).\end{align*}
Finally, by Jensen's inequality, we have
$$2H[Y] - H[\pi_U(Y)] \le \log\Big( \sum_{t+U \in G/U} |\Delta \cap (t + U)|^2\Big),$$
as desired.
\end{proof}

The claim and inequality~\eqref{entropytocombinatorics} give

\[\sum_{t+U \in G/U} |\Delta \cap (t + U)|^2 \ge K^2 e^{-M}.\]

By dyadic pigeonholing, there exists real $v \in [0, |\Delta|]$ such that the set $\tilde{S} =\{t+U \in  G/U : |\Delta \cap (t + U)| \in [v, 2v)$ satisfies

\begin{equation}\label{eq:dyadic}
4v^2 |\tilde{S}|\ge \sum_{t + U \in \tilde{S}} |\Delta \cap (t + U)|^2 \ge \frac{K^2e^{-M}}{\log_2(2|\Delta|)}.    
\end{equation}

Let $S \subseteq G$ be any set of representatives of cosets in $\tilde{S}$, so $|S| = |\tilde{S}|$ and $\tilde{S} = \{s + U : s \in S\}$. Since $|\Delta \cap (S + U)| = \sum_{t + U \in \tilde{S}} |\Delta \cap (t + U)| \geq v|\tilde{S}|$, it follows that

\[|\Delta \cap (S + U)| \geq v|\tilde{S}| = \sqrt{|S|} \sqrt{v^2 |\tilde{S}|} \geq \sqrt{|S|} \sqrt{\frac{K^2e^{-M}}{4\log_2(2|\Delta|)}} \geq  \frac{e^{-M/2 - O(1)}}{\sqrt{\log|\Delta|}}K\sqrt{|S|},\]

giving the first part of the conclusion, where we used~\eqref{eq:dyadic} in the penultimate inequality.\\

We now deduce an upper bound for $E_4(\pi_U(S))$. Recall that $\pi_U(S) = \tilde{S}$. Firstly, Lemma~\ref{energygrowthtrivial} implies 
\begin{equation}\label{e4to2Rfinal}E_4(\tilde{S}) \le E_{2R}(\tilde{S})^{2/R},\end{equation}
so it suffices to bound $E_{2R}(\tilde{S})$. Note that

\[E_{2R}(\tilde{S}) = \sum_{t+U \in G/U} \id_{\tilde{S}}^{(R)}(t+U)^2.\]

Going back from $G/U$ to $G$, the term $\id_{\tilde{S}}^{(R)}(t+U)$ counts the number of $R$-tuples $s_{[R]}$ in $S$ such that $s_1 + \dots + s_R \in t + U$. Since $|(s + U) \cap \Delta| \geq v$ for each $s + U \in \tilde{S}$, it follows that 
\[\id_{\tilde{S}}^{(R)}(t+U) \leq v^{-R} \sum_{x \in t + U} \id_{\Delta \cap (S + U)}^{(R)}(x).\]

Hence,
\begin{equation} E_{2R}(\tilde{S}) \leq v^{-2R} \sum_{t + U \in G/U} \Big(\sum_{x \in t + U} \id_{\Delta \cap (S + U)}^{(R)}(x)\Big)^2.\label{e2rtildetoS}\end{equation}

By the Cauchy-Schwarz inequality, we have
\begin{equation}\label{csforenergy}\Big(\sum_{x \in t + U} \id_{\Delta \cap (S + U)}^{(R)}(x)\Big)^2 \leq |U| \sum_{x \in t + U} \id_{\Delta \cap (S + U)}^{(R)}(x)^2.\end{equation}

Combining~\eqref{e2rtildetoS} and~\eqref{csforenergy} with the tight energy assumption, we get
\[E_{2R}(\tilde{S}) \leq v^{-2R} |U| \sum_{x \in G} \id_{\Delta \cap (S + U)}^{(R)}(x)^2 = v^{-2R} \se_{2R}(\Delta \cap (S + U)) \leq v^{-2R} \se_{2R}(\Delta) \leq (v^{-1}CK)^{2R}.\]

Note that \eqref{eq:dyadic} implies inequality $vK^{-1} \leq O(e^{M/2}\sqrt{\log |\Delta|} \sqrt{|S|})$. Recalling~\eqref{e4to2Rfinal}, we obtain
\[E_4(\pi_U(S)) \leq E_{2R}(\tilde{S})^{2/R} \leq C^4 (v^{-1}K)^4 \leq O(C^4) \Big(e^{M/2}\sqrt{\log |\Delta|} \sqrt{|S|}\Big)^4 = O\Big(e^{2M} \log^2 |\Delta|\,\, C^4\Big)\,|S|^2,\]
completing the proof.\end{proof}

\section{Passing to a single subsystem}\label{sec:singlesubsystem}
We now take a step back and revisit the ideal scenario where $\Delta$ is a union of coset systems. Recall that passing to a single coset system $S + U$ with $S$ Sidon and $U$ a subspace, we had $Y = S + U$ and $Z = U$. One should think of the $X_{[r]}$ present in Proposition~\ref{prop:independencetoasymmetricbsg} as being supported on a single $S + U$. As most of the higher additive energy of $\Delta$ (in this ideal scenario) is supported on tuples coming from a single coset system, this motivates $X_{[r]} = X_{[R]}$ within $(X_{[R]}, X_{(R, 2R]})$ conditioned on $\sum X_{[R]} = \sum X_{(R, 2R]}$. Unfortunately, this procedure does not give the necessary quantitative bounds for Theorem~\ref{thm:theoremenroute} (in particular, it would give the theorem with bounds $O(R\log(C))$ or $O(|\Delta| + \log(C))$). Thankfully, a dyadic pigeonholing procedure combined with Lemma~\ref{lem:comparedsmaller} rectifies this situation. \\

To state the proposition, we need the concept of exchangeable random variables.
\begin{defin}
We say that random variables $X_1, \dots, X_r$ are \textit{exchangeable} if for any permutation $\sigma \in \on{Sym}_{[r]}$, $(X_{\sigma(1)}, \dots, X_{\sigma(r)})$ and $X_{[r]}$ have the same distribution.     
\end{defin}

\begin{proposition}\label{prop:mainasymmetricbsgprop}
Assume the hypotheses of Theorem~\ref{thm:mainthm}. Then there exists an integer $r \le R/2$ with $\sqrt{\log(R)} \le \log(r) \le \log(R)^{3/4}$, exchangeable $\Delta$-valued random variables $X_1, \dots, X_r$ and a positive quantity $m \leq O\Big(\frac{\log|\Delta|}{\log r\, \log\log(R)}\Big)$ such that

\begin{equation}\sum_{i \in [r]} H[X_i] - H[X_{[r]}] \leq rm\label{eqn:mainasymmetricbsgprop1}\end{equation}

and

\begin{equation}\mathcal{E}(X_{[r]}) \geq 2r\log(K) - (12R + 4r)\log(C) - rm.\label{eqn:mainasymmetricbsgprop2}\end{equation}

\end{proposition}

\begin{proof}[Proof of Proposition~\ref{prop:mainasymmetricbsgprop}.]
Let $X_{[2R]}$ be an additive $2R$-tuple in $\Delta$ chosen uniformly at random. Note that
\begin{equation}\label{varsfullenergy}\mathcal{E}(X_{[R]}) = \log \se_{2R}(\Delta) \geq 2R \log K\end{equation}
and the variables $X_{[R]}$ are exchangeable.\\
\indent Let $h(X_{[j]}) = \frac{1}{j} H[X_{[j]}]$. Since $X_{[R]}$ is exchangeable, we have $H[X_{[2^j]}] = H[X_{[2^j + 1, 2^{j+1}]}]$, so
\[h(X_{[2^j]}) = 2^{-j} H[X_{[2^j]}] = 2^{-j-1} (H[X_{[2^j]}] + H[X_{[2^j + 1, 2^{j+1}]}]) \ge 2^{-j-1}H[X_{2^{j+1}}] = h(X_{[2^{j + 1}]}).\]

Let $\ell$ be the largest integer such that $2^\ell \leq R$, and let $\ell_1 = \lceil \sqrt{\log(R)} \rceil$ and $\ell_2 = \lfloor  \log(R)^{3/4} \rfloor$. For sufficiently large $R$ we have $\ell_1 < \ell_2$. We shall take $r = 2^j$ with $\ell_1 \leq j \leq \ell_2$.\\

Observe the inequality

\[\sum_{j = \ell_1}^{\ell_2} (h(X_{[2^j]}) - h(X_{[2^{j + 1]}]})) \leq \sum_{j = 0}^\ell (h(X_{[2^j]}) - h(X_{[2^{j + 1]}]})) = h(X_1) - h(X_{[2^{\ell + 1}]}) \leq H[X_1] \le \log|\Delta|.\]

Also, for sufficiently large $R$,

\[\sum_{j = \ell_1}^{\ell_2} \frac{1}{j} \geq \log \ell_2 - \log \ell_1 - O(1) \geq \Omega(\log \log(R)).\]

Hence,

\[\sum_{j = \ell_1}^{\ell_2} \frac{1}{j} \Big( j(h(X_{[2^j]}) - h(X_{[2^{j + 1]}]}))\Big) \leq O\Big(\frac{ \log|\Delta|}{\log \log R}\Big) \sum_{j = \ell_1}^{\ell_2} \frac{1}{j},\]

Hence, by pigeonholing, there exists some $j \in [\ell_1, \ell_2]$ such that

\begin{equation}\label{eq:pigeonholed}
j(h(X_{[2^j]}) - h(X_{[2^{j + 1]}]})) \leq O\Big(\frac{\log|\Delta|}{\log\log(R)}\Big).    
\end{equation}

Set $r = 2^j$ and $m_{\mathrm{ind}} = h(X_{[2^j]}) - h(X_{[2^{j + 1]}]})$, which by inequality above is at most $O\Big(\frac{\log|\Delta|}{\log r\, \log\log(R)}\Big)$. This represents the gain over the choice of random variables $X_{[r]} = X_{[R]}$ within $(X_{[R]}, X_{(R, 2R]})$ conditioned on $\sum X_{[R]} = \sum X_{(R, 2R]}$. To complete the proof, we must show that this choice preserves an appropriate amount of energy while having the appropriate approximate independence properties. The approximate independence properties will primarily follow from \eqref{eq:pigeonholed} while the preservation of energy will follow from Lemma~\ref{energygrowthtrivial}

For $i \in [r]$ and $x_{[r+1, 2r]} \in \Delta^{[r+1, 2r]}$, define $Y_{i, x_{[r+1,2r]}} = (X_i |X_{[r + 1, 2r]} = x_{[r+1,2r]})$. Eventually, we shall obtain the desired random variables as the $r$-tuple of variables $(Y_{i, x_{[r+1,2r]}})_{i \in [r]}$ for some $_{[r+1,2r]}$, which will satisfy the hypotheses of Proposition~\ref{prop:independencetoasymmetricbsg}. We first require an approximate independence estimate.

\begin{claim}\label{nearindeppropforY}
    We have
    \[\sum_{i \in [r]} H[X_i| X_{[r + 1, 2r]}] - H[X_{[r]}| X_{[r + 1, 2r]}] \leq I(X_{[r]} : X_{[r + 1, 2r]}).\]
\end{claim}

\begin{proof}
    By submodularity and exchangeability, we have
    \[\sum_{i \in [r]} H[X_i| X_{[r + 1, 2r]}] \leq \sum_{i \in [r]} H[X_i| X_{[r + 1, r + i - 1]}] \leq \sum_{i \in [r]} H[X_i| X_{[i - 1]}],\]
    which by the chain rule equals $H[X_{[r]}]$. Hence
    \[\sum_{i \in [r]} H[X_i| X_{[r + 1, 2r]}] - H[X_{[r]}| X_{[r + 1, 2r]}] \leq H[X_{[r]}] - H[X_{[r]}| X_{[r + 1, 2r]}] = I(X_{[r]} : X_{[r + 1, 2r]}).\qedhere\]
\end{proof}

Recall that $m_{\mathrm{ind}} = h(X_{[r]}) - h(X_{[2r]}) = \frac{1}{2r}(2H[X_{[r]}] - H[X_{[2r]}]) = \frac{1}{2r}(H[X_{[r]}] + H[X_{[r+1,2r]}] - H[X_{[2r]}])$, using that $X_{[2r]}$ are exchangeable. Hence, $I[X_{[r]} : X_{[r + 1, 2r]}] = 2rm_{\mathrm{ind}}$.\\ 

To show the first hypothesis of Proposition~\ref{prop:independencetoasymmetricbsg}, i.e. that most of the energy is witnessed by the variables, we first use Lemma~\ref{lem:comparedsmaller} to obtain

\[\mathcal{E}(X_{[r]}) \ge 2\mathcal{E}(X_{[R]}) - \mathcal{E}_{4R - 2r}.\]

By convexity of entropic energies (Lemma~\ref{energygrowthtrivial} with $\theta = \frac{2R - 2r}{2R - r}$), we have 

\[\mathcal{E}_{4R - 2r} \le \frac{r}{R} \mathcal{E}_{2R} + \Big(1 - \frac{r}{R} \Big) \mathcal{E}_{4R}.\]

From~\eqref{varsfullenergy} and assumptions on $\Delta$, it follows that

\begin{align*}\mathcal{E}(X_{[r]}) \geq & 2\mathcal{E}(X_{[R]}) - \frac{r}{R} \mathcal{E}_{2R} - \Big(1 - \frac{r}{R} \Big) \mathcal{E}_{4R}\\
\geq &4R\log(K) - \frac{r}{R} 2R(\log K + \log C)  - \Big(1 - \frac{r}{R} \Big)  4R(\log K + \log C)\\ \geq &2r\log(K) - 4R\log(C).\end{align*}

We now calculate that

\begin{align}
&\sum_{x_{[r+1, 2r]} \in \Delta^{[r+1, 2r]}} \mathbb{P}(X_{[r + 1, 2r]} = x_{[r+1, 2r]})\mathcal{E}(X_{[r]}| X_{[r + 1, 2r]} = x_{[r+1, 2r]})\nonumber\\
&\hspace{2cm}=\sum_{x_{[r+1, 2r]} \in \Delta^{[r+1, 2r]}} \mathbb{P}(X_{[r + 1, 2r]} = x_{[r+1, 2r]})\nonumber\\
&\hspace{5cm}\Big(2H\Big[X_{[r]}|X_{[r + 1, 2r]} = x_{[r+1, 2r]}\Big] - H\Big[\sum X_{[r]} | X_{[r + 1, 2r]} = x_{[r+1, 2r]}\Big]\Big)\nonumber\\
&\hspace{2cm}=2H[X_{[r]}| X_{[r + 1, 2r]}] - H\left[\sum X_{[r]}| X_{[r + 1, 2r]}\right] \nonumber\\
&\hspace{2cm}= \mathcal{E}(X_{[r]}) - 2I[X_{[r]} : X_{[r + 1, 2r]}] + I\left[\sum X_{[r]}: X_{[r + 1, 2r]}\right] \nonumber\\
&\hspace{2cm}\geq \mathcal{E}(X_{[r]}) - 2I[X_{[r]} : X_{[r + 1, 2r]}]  \nonumber\\
&\hspace{2cm}\ge 2r\log(K) - 4R\log(C) - 4rm_{\on{ind}}.\label{almostfullenergyforY}
\end{align}

Recall the definition $Y_{i, x_{[r+1,2r]}} = (X_i | X_{[r+1,2r]} = x_{[r+1, 2r]})$ for $i \in [r]$ and $x_{[r+1, 2r]} \in \Delta^{[r+1, 2r]}$. In this final part of the proof, we simplify the notation, and write $\tilde{X}$ instead of $X_{[r+1,2r]}$ and $\tilde{x}$ for $r$-tuples in $\Delta^{[r+1, 2r]}$. This simplifies the notation for the new variables $Y_{i, \tilde{x}} = (X_i | \tilde{X} = \tilde{x})$.\\

Claim~\ref{nearindeppropforY} implies that
\[\sum_{\tilde{x} \in \Delta^{[r+1, 2r]}} \mathbb{P}(\tilde{X} = \tilde{x})\Big(\sum_{i \in [r]} H[Y_{i, \tilde{x}}] - H[Y_{[r], \tilde{x}}]\Big) \leq 2rm_{\on{ind}}.\]
Note that $\sum_{i \in [r]} H[Y_{i, \tilde{x}}] - H[Y_{[r], \tilde{x}}]$ is non-negative for all $\tilde{x}$. Let $B_1 \subseteq \Delta^{[r+1, 2r]}$ be the set of all $\tilde{x}$ such that $\sum_{i \in [r]} H[Y_{i, \tilde{x}}] - H[Y_{[r], \tilde{x}}] \geq 6rm_{\on{ind}}$. Then
\[\sum_{\tilde{x} \in B_1} \mathbb{P}(\tilde{X} = \tilde{x}) \leq \frac{1}{3}.\]

Furthermore, from~\eqref{almostfullenergyforY}, we obtain
\[\sum_{\tilde{x} \in \Delta^{[r+1, 2r]}} \mathbb{P}(\tilde{X} = \tilde{x})\mathcal{E}(Y_{[r], \tilde{x}}) \geq 2r\log(K) - 4R\log(C) - 4rm_{\on{ind}},\]
implying
\[\sum_{\tilde{x} \in \Delta^{[r+1, 2r]}} \mathbb{P}(\tilde{X} = \tilde{x})\Big(2r\log(K) + 2r\log(C) - \mathcal{E}(Y_{[r], \tilde{x}})\Big) \leq (4R + 2r)\log(C) + 4rm_{\on{ind}}.\]
We now proceed similarly to the previous inequality. Note that $2r\log(K) + 2r\log(C) - \mathcal{E}(Y_{[r], \tilde{x}})$ is non-negative for all $\tilde{x}$. Let $B_2 \subseteq \Delta^{[r+1, 2r]}$ be the set of all $\tilde{x}$ such that $2r\log(K) + 2r\log(C) - \mathcal{E}(Y_{[r], \tilde{x}}) \geq (12R + 6r)\log(C) + 12rm_{\on{ind}}$. Then
\[\sum_{\tilde{x} \in B_2} \mathbb{P}(\tilde{X} = \tilde{x}) \leq \frac{1}{3}.\]

In particular, there exists $\tilde{x} \in \Delta^{[r + 1, 2r]} \setminus (B_1 \cup B_2)$ such that $\mathbb{P}(\tilde{X} = \tilde{x}) > 0$. For such $\tilde{x}$ we thus have

\[\sum_{i \in [r]} H[Y_{i, \tilde{x}}] - H[Y_{[r], \tilde{x}}] \leq 6rm_{\on{ind}}\]

and

\[2r\log(K) - (12R + 4r)\log(C) - 12rm_{\on{ind}} \leq  \mathcal{E}(Y_{[r], \tilde{x}}).\qedhere\]
\end{proof}

\section{Almost-independent random variables with controlled growth}

Our next task is to strengthen the conclusion of Proposition~\ref{prop:mainasymmetricbsgprop} to the following theorem, in which we find an almost-independent pair of random variables with expected entropic growth. 

\begin{theorem}\label{thm:mainasymmetricbsgprop}
Assume the hypotheses of Theorem~\ref{thm:mainthm}. Then there exists an integer $r \le R/2$ with $\sqrt{\log(R)} \le \log(r) \le \log(R)^{3/4}$, a $\Delta$-valued random variable $Y$ and a $G$-valued random variable $Z$ with $H[Z] \le r\log|\Delta|$ such that
\begin{equation}2H[Y] - (H[Y + Z] - H[Z]) \ge 2\log(K) - 4m_{\mathrm{add}}\label{mainasymmetricbsgpropConcl1}\end{equation}
and
\begin{equation}I[Y:Z] \le 2m_{\mathrm{ind}}\label{mainasymmetricbsgpropConcl2}\end{equation}
where we can take 
\[m_{\mathrm{add}} \leq O\Big(2^{-\sqrt{\log R}} R \log C + \frac{\log|\Delta|}{\log\log(R)\, \log r}\Big)\] 
and
\[m_{\mathrm{ind}} \leq O\Big(\frac{\log|\Delta|}{\log\log(R)\, \log r}\Big).\]
\end{theorem}

In the light of Proposition~\ref{prop:mainasymmetricbsgprop}, we only need to obtain such a pair of variables from the sequence of variables constructed in the previous step.\\

\begin{proposition}\label{prop:independencetoasymmetricbsg}
Assume the hypothesis of Theorem~\ref{thm:mainthm}. Let $r \in [R/2]$ with $\sqrt{\log(R)} \le \log(r) \le \log(R)^{3/4}$, and suppose that $X_{[r]}$ is an exchangeable $\Delta^r$-valued tuple satisfying
$$\mathcal{E}(X_{[r]}) \ge 2r\log(K) - rm_{\mathrm{add}} \quad \text{ and } \quad \Big(\sum_{i \in [r]} H[X_i]\Big) - H[X_{[r]}] \le rm_{\mathrm{ind}}$$
with $m_{\mathrm{add}}$ and $m_{\mathrm{ind}}$. Then there exist a $\Delta$-valued random variable $Y$ and a $G$-valued random variable $Z$ with $H[Z] \le r\log|\Delta|$ such that inequalities~\eqref{mainasymmetricbsgpropConcl1}, with term $m_{\mathrm{add}} + 2\log C$ in place of $m_{\mathrm{add}}$, and~\eqref{mainasymmetricbsgpropConcl2} both hold.
\end{proposition}

Before proceeding with the proof, let us give a brief motivation. Recall that we expect that $X_1, \dots, X_r$ take values inside a single coset subsystem $\Delta' = \Delta \cap (S + U)$. Our goal now is to obtain a pair of almost independent random variables with expected entropic growth. There are natural candidates for this, namely $Y$ to be a single variable $X_i$ and $Z$ to be the sum of predecessors $X_1 + \dots + X_{i-1}$. Note that $I[Y : Z] = I[X_i : \sum X_{[i-1]}] \leq I[X_i : X_{[i-1]}]$. From the almost independence assumption, we know that this is at most $rm_{\on{ind}}$. However, we need a much stronger bound of $O(m_{\on{ind}})$. The fact that $X_{[r]}$ are exchangeable allows us to achieve this, by observing that $i \mapsto I[X_i : X_{[i - 1]}]$ is non-decreasing in $i$. Essentially, what happens here is that exchangeable almost independent random variables can be treated as a stochastic process of independent random variables, with minimal additional errors in entropy.

\begin{proof}[Proof of Proposition~\ref{prop:independencetoasymmetricbsg}]
We shall pick $Y = X_i$ for some $i$ and $Z = \sum X_{[i - 1]}$ for $i \le r$. Note that by construction, we have $H[Z] \le r\log|\Delta|$. The index $i$ will be determined via a pigeonhole argument.

Let $s = r/2$. By Lemma~\ref{lem:comparedsmaller}, we see that

\[\mathcal{E}(X_{[s]}) \ge 2\mathcal{E}(X_{[r]}) - \mathcal{E}_{4r - 2s} \ge 4r\log K - 2rm_{\mathrm{add}} - 2(2r - s)(\log K + \log C) = 2s\log K - 2r(m_{\mathrm{add}} + 2\log C).\]

It follows that

\[H\left[\sum X_{[s]}\right] = 2H[X_{[s]}] - \mathcal{E}(X_{[s]}) \le 2sH[X_1] - 2s\log(K) + 4s(m_{\mathrm{add}} + 2\log C).\]

Note also the identity
\[H\left[\sum X_{[s]}\right] = \sum_{i \in [s]} H\left[\sum X_{[i]}\right] - H\left[\sum X_{[i-1]}\right],\]
where we interpret $\sum X_\emptyset$ as the constant variable 0.\\

Hence, by the pigeonhole principle, there exists some $i_0 \in [s]$ such that letting $Y = X_{i_0}$ and $Z = \sum X_{[i_0 - 1]}$, we have

$$H[Y + Z] - H[Z] \le 2H[X_1] - 2\log(K) + 4(m_{\mathrm{add}} + 2\log C).$$

Since $X_{[r]}$ is exchangeable, we have $H[X_1] = H[Y]$, so 
\[2H[Y] - (H[Y + Z] - H[Z]) \geq 2H[X_1] - \Big(2H[X_1] - 2\log(K) + 4(m_{\mathrm{add}} + 2\log C)\Big) = 2\log(K) - 4(m_{\mathrm{add}} + 2\log C).\]

This proves the first conclusion of Proposition~\ref{prop:mainasymmetricbsgprop}.\\

To prove the second conclusion, observe first that since $X_{[r]}$ is exchangeable that $i \mapsto I[X_i : X_{[i - 1]}]$ is non-decreasing in $i$. This is because

$$I[X_i : X_{[i - 1]}] = H[X_i] - H[X_i| X_{[i - 1]}].$$

Then since $X_i$ are exchangeable, we have

$$H[X_i| X_{[i - 1]}] = H[X_{i + 1}| X_{[i - 1]}].$$

Since conditioning on more variables can only decrease the entropy, we obtain
$$ H[X_{i + 1}| X_{[i - 1]}] \ge H[X_{i + 1}| X_{[i]}].$$

Therefore, 
$$I[X_i : X_{[i - 1]}] = H[X_i] - H[X_i| X_{[i - 1]}] = H[X_{i+1}] - H[X_{i+1}| X_{[i - 1]}] \leq H[X_{i+1}] - H[X_{i+1}| X_{[i]}] = I[X_{i+1} : X_{[i]}],$$
proving monotonicity in $i$.\\

By repeatedly expanding the mutual information terms and invoking the chain rule, we obtain

\begin{align*}\sum_{i \in [r]} I[X_i: X_{[i - 1]}] = & \sum_{i \in [r]}H[X_i] - H[X_i | X_{[i-1]}] \\
= &\Big(\sum_{i \in [r]} H[X_i] \Big)- \Big(\sum_{i \in [r]}H[X_i | X_{[i-1]}]\Big) = \Big(\sum_{i \in [r]} H[X_i]\Big) - H[X_{[r]}] \le r m_{\mathrm{ind}}.\end{align*}

By non-decreasing of $i \mapsto I[X_i: X_{[i - 1]}]$, it follows that for $i \ge i_0$, $I[X_i: X_{[i - 1]}] \ge I[X_{i_0}: X_{[i_0 - 1]}]$. Using this fact and $i_0 \leq s \leq r/2$,

$$\sum_{i = 1}^r I[X_i: X_{[i - 1]}] \ge \sum_{i \ge i_0}I[X_i: X_{[i - 1]}] \ge \frac{r}{2} I[X_{i_0}: X_{[i_0 - 1]}].$$

It follows that

$$I[X_{i_0}: X_{[i_0 - 1]}] \le 2m_{\mathrm{ind}}.$$

Submodularity implies $I\Big[X_{i_0}: \sum X_{[i_0 - 1]}\Big] \leq I[X_{i_0}: X_{[i_0 - 1]}]$, proving the proposition.\end{proof}

\begin{proof}[Proof of Theorem~\ref{thm:mainasymmetricbsgprop}]
    Apply Proposition~\ref{prop:mainasymmetricbsgprop} to find $r \le R/2$ with $\sqrt{\log(R)} \le \log(r) \le \log(R)^{3/4}$, exchangeable $\Delta$-valued random variables $X_1, \dots, X_r$ and a positive quantity $m \leq O\Big(\frac{\log|\Delta|}{\log r\, \log\log(R)}\Big)$ such that~\eqref{eqn:mainasymmetricbsgprop1} and~\eqref{eqn:mainasymmetricbsgprop2} hold. We may apply Proposition~\ref{prop:independencetoasymmetricbsg} with $m_{\on{add}} = O\Big(\frac{R}{r} \log C + m\Big)$ and $m_{\on{ind}} = O(m)$. The claim follows from Proposition~\ref{prop:independencetoasymmetricbsg}.
\end{proof}

\section{Making almost-independent random variables independent}
At this point, we have obtained an asymmetric Balog-Szemer\'edi-Gowers type condition for the random variables $Y$ and $Z$. Similarly to the entropic Balog-Szemer\'edi-Gowers theorem, our goal is to make these almost independent random variables independent. We first require the following lemma, which is a slight strengthening of the Madiman's inequality (Theorem I in~\cite{Madiman}), which itself generalizes an inequality of Kaimanovich and Vershik (Proposition 1.3 in~\cite{KVineq}).\\

We say that random variables $X$ and $X'$ are \textit{independent conditional on a random variable $Y$} if $H[X, X'|Y] = H[X|Y] + H[X'|Y]$.

\begin{lemma}
    Let $X, X'$ and $Y$ be random variables such that $X$ and $X'$ are independent conditional on $Y$. Then
    \[H[X + X' + Y] - H[Y] \leq (H[X + Y] - H[Y]) + (H[X' + Y] - H[Y]) + I[X:Y] + I[X' : Y].\]
\end{lemma}

\begin{proof}
    We have
    \begin{align*}
        0 &\leq I[X : X' | X + X' + Y] = H[X | X + X'  + Y] + H[X' | X + X'  + Y] - H[X, X' | X + X'  + Y]\\
        &= H[X, X' + Y] + H[X', X+ Y] - H[X, X', Y] - H[X + X' + Y]\\
        &\leq H[X' + Y] + H[X] + H[X + Y] + H[X'] - H[X, X'| Y] - H[Y] - H[X + X' + Y]\\
        &= (H[X + Y] - H[Y]) + (H[X' + Y] - H[Y]) \\
        &\hspace{2cm}+ H[X] + H[X'] - H[X| Y] - H[X'| Y] + H[Y]- H[X + X' + Y].
    \end{align*}

    Hence
    \begin{align*}H[X + X' + Y] - H[Y] \leq &(H[X + Y] - H[Y]) + (H[X' + Y] - H[Y])\\
    &\hspace{2cm}+ H[X] - H[X| Y] + H[X'] - H[X'| Y]\\
    = &(H[X + Y] - H[Y]) + (H[X' + Y] - H[Y]) + I[X : Y] + I[X' : Y].\qedhere
    \end{align*}
\end{proof}

\vspace{\baselineskip}
The next result follows from the above lemma. 

\begin{proposition}\label{genMadimanIteration1} Let $X$ and $Y$ be random variables such that $I[X : Y] \leq k$. Let $X_1, \dots, X_{2s}$ be independent trials of $X$ conditional on $Y$. Then
\[H[X_1 + \dots + X_{2s} + Y] - H[Y] \leq 2(H[X_1 + \dots + X_{s} + Y] - H[Y]) + 2sk.\]
\end{proposition}

\begin{proof}
    Note that $X_1 + \dots + X_s$ and $X_{s+1} + \dots + X_{2s}$ are independent conditional on $Y$ as 
    \[I[X_1 + \dots + X_s : X_{s+1} + \dots + X_{2s} | Y] \leq I[X_{[s]}: X_{[s+1, 2s]} | Y] = 0.\]
    By the previous lemma we have
    \begin{align*}H[X_1 + \dots + X_{2s} + Y] - H[Y] \leq & 2(H[X_1 + \dots + X_{s} + Y] - H[Y]) + 2I[X_1 + \dots + X_s : Y]\\
    \leq &2(H[X_1 + \dots + X_{s} + Y] - H[Y]) + 2I[(X_1, X_2, \dots, X_s) : Y].\end{align*}
    To estimate the remaining term, note that 
    \[I[(X_1, X_2, \dots, X_s) : Y] = H[X_1, \dots, X_s] - H[X_1, \dots, X_s | Y] \leq s H[X] - sH[X |Y] \leq sk,\]
    where we used the fact that $H[X_1, \dots, X_s | Y] = \sum_{i \in [s]} H[X_i|Y]$ due to the definition of $X_1, \dots, X_s$.
\end{proof}

Iterating the proposition above allows us to have an excellent control over the entropy of the sum of many independent trials of $X$ conditional on $Y$.

\begin{corollary}\label{cor:bsgprocedure}
     Let $X$ and $Y$ be random variables such that $H[X + Y] - H[Y] \leq m_1$ and $I[X : Y] \leq m_2$. Let $X_1, \dots, X_{s}$ be independent trials of $X$ conditional on $Y$ with $s$ a power of two. Then
\[H[X_1 + \dots + X_{s} + Y] \leq H[Y] + sm_1 + s\log_2(s)m_2.\]
\end{corollary}

\begin{proof}
    To simplify notation, let $s = 2^d$, and write $sX$ for $X_1 +  \dots + X_s$. Applying Proposition~\ref{genMadimanIteration1} $d$ times we get
    \begin{align*}H[2^dX + Y] - H[Y] &\leq 2(H[2^{d-1}X + Y] - H[Y]) + 2^{d}m_2 \\
    &\leq 2^2(H[2^{d-2}X + Y] - H[Y]) + 2\cdot 2^{d-1} m_2 +2^{d}m_2\\
    &\leq  2^3(H[2^{d-3}X + Y] - H[Y]) + 2^2 \cdot 2^{d-2}m_2 + 2\cdot 2^{d-1} m_2 +2^{d}m_2\\
    &\hspace{4cm}\dots\\
    &\leq2^d(H[X + Y] - H[Y]) + 2^{d-1} \cdot 2 m_2 + \dots + 2\cdot 2^{d-1} m_2 +2^{d}m_1\\
    &\leq 2^d m_1 + d2^{d}m_2.\qedhere\end{align*}
\end{proof}

\section{Obtaining the desired subspace and completing the proof}\label{sec:finalstep}

The goal of this section is to leverage controlled entorpic growth conclusion we obtained to obtain genuine algebraic structure. We then use this structure to finish the proof of Theorem~\ref{thm:theoremenroute}. This procedure relies on the following result of Cohen and Zakharov. For random variables $X$ and $Y$, we define $s[X;Y] = H[X] + H[Y] - H[X+Y]$.

\begin{theorem}[\cite{CZ},Corollary 3]\label{czthm}
    There exists an absolute constant $C$ such that the following holds. Let $\varepsilon > 0$ and let $L = \varepsilon^{-C\varepsilon^{-1}}$.\\
    \indent Let $X$ and $Y$ be $G$- valued random variables with $s = s[X;Y]$. Then there exists a subspace $V$ of dimension at most $L(H[X] + H[Y])$ such that 
    \[H[X|\pi_V(X)], H[Y|\pi_V(Y)] \geq s - \varepsilon(H[X] + H[Y]).\]
\end{theorem}

\noindent\textbf{Remark.} Cohen and Zakharov work in $\mathbb{F}_2^n$, but, in the light of~\cite{Marton2}, their results carry over to $\mathbb{F}_p^n$.

We now deduce the following consequence of Theorem~\ref{czthm}. Informally, it says that random variables with controlled entropic growth have a reasonably small subspace which explains this growth. 

\begin{theorem}\label{thm:czcorollary}
 Let $X$ be a $G$-valued random variable and $X_1, \dots, X_r$ be independent copies of $X$ with $H[X_1 + \cdots + X_r] \le rk$. Let $\eta > 0$. Then there exists a subspace $V$ of $G$ such that $H(\pi_V(X)) \le (1 + \eta)k$
and
\[ \dim V \leq 2^{O(\eta^{-1}\log r \log(\eta^{-1}\log r))} H[X].\]
\end{theorem}

\noindent\textbf{Remark.} Note that $H(X + U_V) - H(U_V) = H(\pi_V(X))$.\\

\begin{proof}
Suppose, without loss of generality, that $r$ is a power of $2$. By a \textit{dyadic interval}, we mean an interval of the form $[\ell 2^d + 1, (\ell + 1)2^d] \subseteq [r]$ for $\ell < 2^{-d}r$ and $0 \leq d \leq \log_2 r$. Under inclusion, the dyadic intervals inside $[r]$ form a binary tree, where the root is $[r]$ and leaves are singletons, so there are $\log_2 r + 1$ levels. We write $\mathcal{D}$ for the set of all dyadic intervals. Note also that each $J \in \mathcal{D}$ that is not a leaf, has precisely two children, whose union is $J$.\\
\indent For $I$ a dyadic interval, let $S_I = \sum_{i \in I} X_i$ be the sum of the random variables indexed by elements of $I$. Note that $S_I$ has the same distribution for all dyadic intervals of the same length.\\
\indent For a subspace $W$, consider the quantity

\[\Phi(W) = \sum_{J \in \mathcal{D} \setminus \{[r]\}}  H[\pi_W(S_J)].\]

We shall apply an iterative argument in which we increase the subspace $W$ at each step, starting with $W = 0$. The procedure terminates when $H[\pi_W(X)] \leq (1 + \eta)k$.\\

Assume thus that $H[\pi_W(X)] \geq (1 + \eta)k$. In the following sum, we sum over all pairs $(J_0, J_1)$ of siblings in our binary tree of dyadic intervals. By a telescoping argument, we have

\[\sum_{\ssk{J \in \mathcal{D}, |J| \geq 2\\J_0, J_1 \text{ children of }J}} s[\pi_W(S_{J_0}); \pi_W(S_{J_1})] =  \sum_{i \in [r]} H[\pi_W(X_i)] - H[\pi_W(X_1) + \dots + \pi_W(X_r)] \geq rH(\pi_W(X)) - rk,\]
as 
\[H[\pi_W(X_1) + \dots + \pi_W(X_r)] = H[\pi_W(S_{[r]})] \leq H[S_{[r]}] \leq rk.\]

Note that by assumption $H[\pi_W(X)] \geq (1 + \eta)k$, we have $H[\pi_W(X)] - k \geq \frac{\eta}{1 + \eta}H[\pi_W(X)] \geq \frac{\eta}{2}H[\pi_W(X)]$, so actually

\[\sum_{\ssk{J \in \mathcal{D}, |J| \geq 2\\J_0, J_1 \text{ children of }J}} s[\pi_W(S_{J_0}); \pi_W(S_{J_1})] \geq  \frac{\eta r}{2} H[\pi_W(X)].\]

Since

\[\sum_{J \in \mathcal{D}, |J| \geq 2} |J| = r\log_2(r),\]

we have

\[\frac{\eta r}{2} H[\pi_W(X)] \geq \frac{\eta}{2 \log_2 r} \sum_{J \in \mathcal{D}, |J| \geq 2} |J|\,H[\pi_W(X)]\]

by pigeonholing, one finds that there exists some dyadic interval $J$ of size at least 2, with children $J_0$ and $J_1$, such that 

\[s[\pi_W(S_{J_0}); \pi_W(S_{J_1})] \geq \frac{\eta}{2\log_2 r}|J|\,H[\pi_W(X)].\]

Since $H[\pi_W(S_{I})] \le |I|H[\pi_W(X)]$ holds for any interval $I$, in particular for children $J_0, J_1$, it follows that for $\varepsilon = \frac{\eta}{4\log_2 r}$ that

\begin{equation}\label{eq:iterationstep}
s[\pi_W(S_{J_0}); \pi_W(S_{J_1})] - \varepsilon\Big(H[\pi_W(S_{J_0})] + H[\pi_W(S_{J_1})]\Big) \geq \frac{\eta |J|H[\pi_W(X)]}{4\log_2 r}.    
\end{equation}

Now apply the Cohen-Zakharov result, Theorem~\ref{czthm} to the random variables $\pi_W(S_{J_0})$ and $\pi_W(S_{J_1})$ taking values in the $\mathbb{F}_p$-vector space $G/W$. We obtain a subspace $V \geq W$ with dimension bounds
\begin{align*}
\dim V &\leq \dim W + \varepsilon^{-O(\varepsilon^{-1})} H[\pi_W(S_{J_0})] \\
&= \dim W + 2^{O(\eta^{-1}\log r \log(\eta^{-1}\log r))} H[\pi_W(S_{J_0})] \\
&\leq \dim W + 2^{O(\eta^{-1}\log r \log(\eta^{-1}\log r))}\,r H[X] \\
&\leq \dim W + 2^{O(\eta^{-1} \log r \log(\eta^{-1}\log r))} H[X]    
\end{align*}

that controls most of the entropy of $\pi_W(S_{J_0})$ and $\pi_W(S_{J_1})$, meaning that

\[H[\pi_W(S_{J_0})|\pi_V(S_{J_0})], H[\pi_W(S_{J_1})|\pi_V(S_{J_1})] \geq \frac{\eta}{4\log_2 r}|J|\,H[\pi_W(X)].\]

Note that

\[\Phi(W) - \Phi(V) \ge H[\pi_W(S_{J_0})|\pi_V(S_{J_0})] + H[\pi_W(S_{J_1})|\pi_V(S_{J_1})] \ge \frac{\eta}{2\log_2r}|J|\,H[\pi_W(X)].\]

Hence

\begin{align}H[U_V] - H[U_W] \leq & O(\dim V - \dim W) \leq 2^{O(\eta^{-1}\log r\log(\eta^{-1}\log r))} |J| \,H[\pi_W(X)] \nonumber\\
\leq & 2^{O(\eta^{-1}\log r \log(\eta^{-1}\log r))} (\Phi(W) - \Phi(V)).\label{dimintermsofphi}\end{align}

We now iteratively obtain $W_0 = 0 \leq W_1 \leq  W_2 \leq \dots \leq W_\ell$ until $H[\pi_{W_\ell}(X)] \leq 2k$. This is possible because $G$ has finitely many dimensions and the lower bound of \eqref{eq:iterationstep} is positive. By inequality~\eqref{dimintermsofphi}, we have
\begin{align*}
H[U_{W_\ell}] = & \sum_{i = 0}^{\ell - 1} H[U_{W_{i + 1}}] - H[U_{W_i}] \\
\le & 2^{O(\eta^{-1}\log r \log(\eta^{-1}\log r))} \sum_{i = 0}^{\ell - 1} (\Phi(W_{i}) - \Phi(W_{i + 1})) \\
=& 2^{O(\eta^{-1}\log r \log(\eta^{-1}\log r))}(\Phi(0) - \Phi(W_\ell))\\
\leq& 2^{O(\eta^{-1}\log r \log(\eta^{-1}\log r))} \Phi(0).  
\end{align*}

Finally, we estimate

\[\Phi(0) \le \sum_{J \in \mathcal{D} \setminus \{[r]\}} H[S_J] \leq \sum_{J \in \mathcal{D} \setminus \{[r]\}} |J|\,H[X] \leq r\log_2r H[X].\]

This gives the desired bound on $H[U_{W_\ell}]$ and hence on the dimension of $W_\ell$.
\end{proof}

With these tools in hand, we are finally ready to prove Theorem~\ref{thm:theoremenroute}. 

\begin{proof}[Proof of Theorem~\ref{thm:theoremenroute}.]
Apply Proposition~\ref{prop:mainasymmetricbsgprop} to obtain a $\Delta$-valued random variable $Y$, a $G$-valued random variable $Z$, a positive integer $r$ such that $\log(R)^{1/2} \leq \log r \leq \log(R)^{3/4}$ and quantities
\[m_{\mathrm{add}} \leq O\Big(2^{-\sqrt{\log R}} R \log C + \frac{\log|\Delta|}{\log\log(R)\, \log r}\Big)\] 
and
\[m_{\mathrm{ind}} \leq O\Big(\frac{\log|\Delta|}{\log\log(R)\, \log r}\Big)\]
such that inequalities~\eqref{mainasymmetricbsgpropConcl1} and~\eqref{mainasymmetricbsgpropConcl2} hold.\\

Take $\eta > 0$ be positive real such that $s := \frac{r}{\eta}$ is a power of two and $\eta \log\log(R) \in (1/2, 1]$. Let $Y_1, \dots, Y_{s}$ be independent trials of $Y$ conditional on $Z$. Our goal eventually is to apply Theorem~\ref{thm:czcorollary} to variables $(Y_{[s]}| Z = z)$ after choosing a suitable $z \in G$. The theorem will provide us with the desired subspace $U$ such that $H[\pi_U(Y|Z = z)]$ is at most $ \frac{1 + \eta}{s}H\left[\sum Y_{[s]}| Z = z\right]$. We prove the following claim. 

\begin{claim} We have the inequality
    \[2H[Y|Z] - \frac{1 + \eta}{s} H\left[\sum Y_{[s]}| Z\right] \geq 2\log(K) - 4m_{\mathrm{add}}- \frac{2}{s}H[Z] - (4 + 2\log_2 s) m_{\on{ind}} - \eta(H[Y+ Z] - H[Z]).\]
\end{claim}

\begin{proof}From~\eqref{mainasymmetricbsgpropConcl1}, we have
   \[2H[Y] - (H[Y + Z] - H[Z]) \ge 2\log(K) - 4m_{\mathrm{add}}.\]
   Inequalities~\eqref{mainasymmetricbsgpropConcl1} and~\eqref{mainasymmetricbsgpropConcl2} and Corollary~\eqref{cor:bsgprocedure} imply that 
    \[H[Y_1 + \dots + Y_s + Z] \leq H[Z] + s (H[Y+ Z] - H[Z]) + s \log_2 s\, m_{\on{ind}}.\]
    Note also that
    \[H[Y_1 + \dots + Y_s|Z]\leq H[Y_1 + \dots + Y_s + Z |Z] \leq H[Y_1 + \dots + Y_s + Z] .\]
    Hence
    \[\frac{1}{s}H\left[\sum Y_{[s]}| Z\right] \leq \frac{1}{s}H[Z] + (H[Y+ Z] - H[Z]) + \log_2 s\, m_{\on{ind}}.\]
    On the other hand,~\eqref{mainasymmetricbsgpropConcl2} implies that $H[Y|Z] = H[Y] - I[Y : Z] \geq H[Y] - m_{\on{ind}}$. Therefore,
    \begin{align*}2H[Y|Z] -& \frac{1 + \eta}{s} H\left[\sum Y_{[s]}| Z\right] \\
    \geq &2H[Y] - 2m_{\on{ind}} - (1 + \eta)\Big(\frac{1}{s}H[Z] + (H[Y+ Z] - H[Z]) + \log_2 s\, m_{\on{ind}}\Big)\\
    \geq & 2H[Y] - (H[Y+ Z] - H[Z]) \\
    &\hspace{2cm}- \frac{2}{s}H[Z] - (4 + 2\log_2 s) m_{\on{ind}} - \eta(H[Y+ Z] - H[Z])\\
    \geq &2\log(K) - 4m_{\mathrm{add}}- \frac{2}{s}H[Z] - (4 + 2\log_2 s) m_{\on{ind}} - \eta(H[Y+ Z] - H[Z]).\qedhere\end{align*}
\end{proof}

Recall that $H[Z] \leq r \log |\Delta|$, and note that $H[Y+Z] - H[Z] \leq H[Y, Z] - H[Z] \leq H[Y] \leq \log |\Delta|$. Note also that $\log_2 s = \log_2 (r \eta^{-1}) \leq \log_2 r + \log \log \log R \leq O(\log r)$. Hence, we have some 
\begin{align*} M = & O\Big(\frac{\log |\Delta|}{\log \log R} + m_{\on{add}} + \log_2 s\, m_{\on{ind}}\Big)\\
\leq & O\Big(\frac{\log |\Delta|}{\log \log R} +2^{-\sqrt{\log R}} R \log C + \frac{\log|\Delta|}{\log\log(R)\, \log r}  +  \log_2 r \frac{\log|\Delta|}{\log\log(R)\, \log r}\Big)\\
\leq & O\Big(\frac{\log |\Delta|}{\log \log R} +2^{-\sqrt{\log R}} R \log C\Big).
\end{align*}
such that the claim above reads as 
 \[2H[Y|Z] - \frac{1 + \eta}{s} H\left[\sum Y_{[s]}| Z\right] \geq 2\log(K) - M.\]

Summing over fibres, we have
\[2H[Y|Z] - \frac{1 + \eta}{s} H\left[\sum Y_{[s]}| Z\right] = \sum_{z \in G} \mathbb{P}(Z = z) \Big(2H[Y|Z = z] - \frac{1 + \eta}{s} H\left[\sum Y_{[s]}| Z = z\right]\Big),\]
 
so there exists a fiber $Z = z$ such that
\[2H[Y|Z = z] - \frac{1 + \eta}{s} H\left[\sum Y_{[s]}| Z = z\right] \geq 2\log(K) - M.\]
By Theorem~\ref{thm:czcorollary}, we have
$\frac{1 + \eta}{s} H\left[\sum Y_{[s]}| Z = z\right] \geq H[\pi_U(Y|Z = z)]$
for some subspace $U$ with dimension at most
$$2^{O\left(\frac{\log(s)}{\eta} \log \frac{\log(s)}{\eta}\right)}\log|\Delta| = O(R \log |\Delta|),$$
giving 
\[2H[Y|Z = z] - H[\pi_U(Y|Z = z)]  \geq 2\log(K) - M\]
proving Theorem~\ref{thm:theoremenroute}.
\end{proof}

\section{Inverse theory}\label{sec:inversetheory}

The argument in the proof of Theorem in~\cite{inverseKM} implies the following proposition, which reduces the inverse theory for Kelley-Meka norm to a study of subsets of $\hat{G}$ with tightly controlled energy. Armed with a stronger result on such sets, we deduce further results in the inverse theory.

\begin{proposition}\label{inversetheoremureductionEnergy}
    Suppose that $G$ is a finite abelian group of odd order and let $\varepsilon, \eta > 0$, $K \geq 1$ and function $f : G \to \mathbb{R}$. Let $r \leq s$ be positive even integers. Suppose that the function $f$ satisfies $\|f\|_{\mathsf{U}^{2,r}} \geq \varepsilon$, $\|f\|_{L^2} \leq K$ and for each $\chi\in \hat{G}$ we have $\hat{f}(\chi) = 0$ or $|\hat{f}(\chi)| \geq \eta$. Then one of the following holds.
    \begin{itemize}
        \item[(i)] \textbf{(Norm growth)} We have $\|f\|_{\mathsf{U}^{2,s}} \geq 3$.
        \item[(ii)] \textbf{(Tightly-controlled energy)} There exists a positive real $v \geq \eta$ such that the set $\Delta = \{\chi \in \hat{G} : |\hat{f}(\chi)| \in [v,2v]\}$ satisfies for all $r \leq t \leq s$
        \[K^{2t} \leq \mathsf{E}_{2t}(\Delta) \leq (CK)^{2t},\]
        where $K = \frac{\varepsilon^2 v^{-2}}{8(\log_2(\eta^{-1}K) + 1)}$ and $C = 72(\log_2(\eta^{-1}K) + 1)\varepsilon^{-2}$.
    \end{itemize}
\end{proposition}
\vspace{\baselineskip}
To prove the theorems in the inverse theory, we also need spectral boosting result. 
\vspace{\baselineskip}
\begin{proposition}[Spectral boosting]\label{specBoost}
    Let $G = U \oplus V$ and $f : G \to \mathbb{R}$. Let $S \subseteq V$ be a $K$-Sidon set, i.e. $\mathsf{E}_4(S) \leq K|S|^2$. Suppose that 
    \[\sum_{\chi \in G} \id_{S + U}(\chi) |\hat{f}(\chi)|^2 \geq \varepsilon \sqrt{|S|}.\]
    Then $\|f\|_{\mathsf{U}^{2,d}} \geq 5$ holds for $d \leq \log_2 |U| + 1$, or 
    \[\exx_{x \in U^\perp} f \circ f(x)^2 \geq \varepsilon^{2}/(200\sqrt{K}).\]
\end{proposition}

\begin{proof} Let us first show that $\|f \circ f\|_{L^2(U^\perp)}\leq 10$. Suppose on the contrary that $ \|f \circ f\|_{L^2(U^\perp)} \geq 10$. Then
\[\exx_{x \in U^\perp} |f\circ f|^2 \geq 100,\]
so we are done.\\

Using Fourier transform we have
    \begin{align*}
        &\sum_{\chi \in G} \id_{S + U}(\chi) |\hat{f}(\chi)|^2 = \sum_{\chi_1, \chi_2} \id_S(\chi_1) \id_U(\chi_2) |\hat{f}(\chi_1 + \chi_2)|^2\\
        &\hspace{2cm}= \exx_{x \in G}  \widecheck{\id_S}(x) \widecheck{\id_{U}}(x) f \circ f(x)\\
        &\hspace{2cm} = \exx_{x \in U^\perp}   \widecheck{\id_{S}}(x) f \circ f(x).
    \end{align*}

    Let $X$ be the set of all $x\in U^\perp$ such that $|\widecheck{\id_{S}}(x)| \geq K' \sqrt{|S|}$ for some $K' > 0$ to be specified later and let $g(x) = \id_X(x) \widecheck{\id_{S}}(x)$.

    \begin{claim}
        We have $\|\widecheck{\id_{S}} - g\|_{L^2(U^\perp)} \leq \frac{\sqrt{K |S|}}{K'}$.
    \end{claim}

    \begin{proof}
        Note that 
        \begin{align*}
            \|\widecheck{\id_{S}} - g\|_{L(U^\perp)}^2 = &\exx_{x \in U^\perp} \id_{X^c}|\widecheck{\id_{S}}(x)|^2 \\
            \leq &\frac{1}{{K'}^2|S|}  \exx_{x \in G} |U| \id_{U^\perp}(x)|\widecheck{\id_{S}}(x)|^4\\
            =&\frac{1}{{K'}^2|S|}  \sum_{\chi} \id_{U}(\chi) (\id_S \circ \id_S) \circ (\id_S \circ \id_S)(\chi).
        \end{align*}

        But $(\id_S \circ \id_S) \circ (\id_S \circ \id_S)(\chi) > 0$ implies that $\chi \in 2S - 2S \subseteq V$, so as $\chi \in U$ we have $\chi = 0$ making only contribution. Thus the expression above is at most
        \[\frac{K|S|^2}{{K'}^2|S|}.\]
    \end{proof}

    By Cauchy-Schwarz inequality we have
    \[\Big|\exx_{x \in U^\perp}   (\widecheck{\id_{S}}(x) -g(x)) f \circ f(x)\Big| \leq \|\widecheck{\id_{S}} - g\|_{L^2(U^\perp)} \|f \circ f\|_{L^2(U^\perp)}.\]

    Define $K' = 100 \varepsilon^{-1} \sqrt{K}$. Since $ \|f \circ f\|_{L^2(U^\perp)} \geq 10$, we have 
    \[\Big|\exx_{x \in U^\perp}   (\widecheck{\id_{S}}(x) -g(x)) f \circ f(x)\Big| \leq \frac{\varepsilon \sqrt{|S|}}{2}.\]
    Hence
    \[\frac{\varepsilon \sqrt{|S|}}{2} \leq \Big|\exx_{x \in U^\perp}   \id_X(x) \widecheck{\id_{S}}(x) f \circ f(x)\Big| \leq K' \sqrt{|S|} \exx_{x \in U^\perp} |f\circ f(x)|.\]
    So 
    \[\exx_{x \in U^\perp} |f\circ f(x)| \geq \varepsilon^{2}/(200\sqrt{K}).\]
    The proposition follows from Cauchy-Schwarz inequality.
\end{proof}

We may now prove the inverse theorems.

\begin{proof}[Proof of Theorem~\ref{inversetheoremu2rStrong}] Argument in the proof of Theorem 2 in~\cite{inverseKM} implies that we may restrict attention to Fourier coefficients that are at least $\frac{\varepsilon^r}{4r} K^{-r}$. Apply Proposition~\ref{inversetheoremureductionEnergy} with $s= 2r$
     to complete the proof or to find a set $\Delta \subseteq \hat{G}$ of characters such that $|\widehat{f}(\chi)| \in [v, 2v]$, $\sqrt{K} \geq v \geq \frac{\varepsilon^r}{4r} K^{-r}$, with tightly controlled energies $\mathsf{E}_{2t}(\Delta)$ in the range $[r, 2r]$, meaning that
     \[(L/C)^{2t} \leq \mathsf{E}_{2t}(\Delta) \leq (CL)^{2t},\]
     where $L = v^{-2}$ and $C = O(\varepsilon^{-2} r \log(\varepsilon^{-1}K))$. Note that $|\Delta| \leq K v^{-2}$.\\
     \indent Apply Theorem~\ref{thm:mainthm} to find a subspace $U \subseteq G$ with
     $$\mathrm{dim}(U) \leq O(r \log|\Delta|) = O(r^2 \log(\varepsilon^{-1} K))$$ 
     a set $S$ with 
     $$|\Delta \cap (S + U)| \ge \frac{L \sqrt{|S|}}{T}$$ 
     and 
    $$\mathsf{E}_4(\pi_U(S)) \leq T|S|^2$$
    where we take
    \begin{equation}\label{eqn:tbound} T \leq (\log |\Delta|)^{O(1)}\, |\Delta|^{O(1/\log\log(r))} C^{O\left(\frac{r}{\exp(\sqrt{\log r})}\right)}.\end{equation}
    Decomposing $G$ as $U \oplus V$ for some subspace $V$, we may without loss of generality assume that $S \subseteq V$ and that $S$ is $T$-Sidon inside $V$. Note that
    \[\sum_{\chi \in \hat{G}} \id_{S + U}(\chi) |\hat{f}(\chi)|^2 \geq v^2 |\Delta \cap (S + U))| \geq v^2 \frac{L \sqrt{|S|}}{T} = T^{-1} \sqrt{|S|}.\]
    
    Apply Proposition~\ref{specBoost} to find a norm increase or
    \[\exx_{x \in U^\perp} f \circ f(x)^2 \geq (2T)^{-O(1)}.\]
    Inequality~\ref{eqn:tbound} gives
    \[T \leq (\varepsilon^{-1} K)^{O(r/\log \log r)} \exp(r \log r / \exp(\sqrt{\log r})).\qedhere\]
    \end{proof}

The proof of Theorem~\ref{inversetheoremRoth} follows the same strategy, except that we may be more efficient when restricting to large spectrum.

\begin{proof}[Proof of Theorem~\ref{inversetheoremRoth}] Starting from assumptions, we have
\[\varepsilon \leq \Big|\exx_{x,a} f_0(x) f_1(x + a)f_2(x + 2a) \Big| = \Big|\sum_{\chi \in \hat{G}} \widehat{f_0}(\chi) \widehat{f_1}(-2\chi) \widehat{f_2}(\chi)\Big|.\]
Let $S \subseteq \hat{G}$ be the collection of all characters $\chi$ such that $|\widehat{f_2}(\chi)| \geq \frac{\varepsilon}{2K^2}$. Then
\begin{align*}\Big|\sum_{\chi \notin S} \widehat{f_0}(\chi) \widehat{f_1}(-2\chi) \widehat{f_2}(\chi)\Big| \leq &\Big|\sum_{\chi \notin S} \widehat{f_0}(\chi) \widehat{f_1}(-2\chi)\Big|\\
\leq &\frac{\varepsilon}{2K}\sqrt{\sum_{\chi \in \hat{G}} |\widehat{f_0}(\chi)|^2} \sqrt{\sum_{\chi \in \hat{G}} |\widehat{f_1}(\chi)|^2} \\
= &\frac{\varepsilon}{2K^2} \|f_0\|_{L^2} \|f_1\|_{L^2} \leq \frac{\varepsilon}{2K^2} K^2 = \varepsilon/2.\end{align*}

Hence, defining $g$ as the inverse Fourier transform of the function $\id_S \hat{f}_2$, we have $\|g\|_{L^2} \leq \|f_2\|_{L^2} \leq K$ and 
\[\varepsilon/2 \leq \Big|\sum_{\chi \in \hat{G}} \widehat{f_0}(\chi) \widehat{f_1}(-2\chi) \widehat{g}(\chi)\Big| =  \Big|\exx_{x,a} f_0(x) f_1(x + a)g(x + 2a) \Big|.\]

Let $r$ be a positive even integer to be specified later. By H\"older's inequality and log-convexity of $L^p$ norms, we have
\begin{align*}\varepsilon/2 \leq \Big|\exx_{x,a} f_0(x) f_1(x + a)g(x + 2a) \Big| \leq & \|f_0\|_{L^{r/(r-1)}} \Big(\exx_{x} \Big|\exx_a f_1(x + a)g(x + 2a) \Big|^{r}\Big)^{1/r}\\
\leq & \|f_0\|_{L^1} \Big(\frac{ \|f_0\|_{L^2}}{ \|f_0\|_{L^1}}\Big)^{\frac{2}{r}} \Big(\exx_{x} \Big|\exx_a f_1(x + a)g(x + 2a) \Big|^{r}\Big)^{1/r}.\end{align*}

Taking $r \geq \log K$, we have 
\[\Omega(\varepsilon) \leq \Big(\exx_{x} \Big|\exx_a f_1(x + a)g(x + 2a) \Big|^{r}\Big)^{1/r},\]
from which the Cauchy-Schwarz inequality implies that
\[\Omega(\varepsilon) \leq \|f_1\|_{\mathsf{U}^{2,r}} \|g\|_{\mathsf{U}^{2,r}}.\]
Either $\|f_1\|_{\mathsf{U}^{2,r}} \geq 3$, so we are done, or $\|g\|_{\mathsf{U}^{2,r}} \geq \Omega(\varepsilon)$. Now we may proceed as in the proof of Theorem~\ref{inversetheoremu2rStrong}, with the argument applied to the function $g$. The difference in final bounds stem from the fact that this time $|\Delta| \leq (2 \varepsilon^{-1} K)^{O(1)}$, without a factor of $r$ in the exponent. This affects inequality~\ref{eqn:tbound}, which now gives
\[T \leq K^{O(1/\log \log r)}\,(r \varepsilon^{-1} \log K)^{r/ \exp(\sqrt{\log r})},\]
completing the proof.
\end{proof}
 
\section{A variant of asymmetric Balog-Szemer\'edi-Gowers theorem}\label{sec:absgvariant}

Recall that we define additive energy between two sets $A$ and $B$ in an ambient group $G$ as
\[\mathsf{E}(A,B) = |\{(a, a', b, b') \in A \times A \times B \times B : a + b = a' + b'\}|.\]
Equivalently,
\[\mathsf{E}(A,B) = \sum_{x \in G} \id_{A} \ast \id_B(x)^2.\]

In this section, we prove Theorem~\ref{absgvariant}. We proceed via the following proposition, which concerns the case when $A$ has `dense' higher order energy.

\begin{proposition}\label{denseHTprop}
    Suppose that $A \subseteq G$ is a set such that $\mathsf{E}_{2r}(A) \geq c^r |A|^{2r-1}$. Then there exists a subspace $U$ of dimension $\dim U \leq (r \log |A|)^{\log \log r + \log \log \log |A|}$ and an element $x \in G$ such that $|A \cap (x + U)| \geq (c/2)^{\log r + \log \log |A|}$. 
\end{proposition}

We first relate the asymmetric Balog–Szemer\'edi–Gowers condition $\mathsf{E}(A, B) \geq c |A|^2|B|$ to the growth of higher order energies of the smaller set $|A|$.

\begin{proposition}\label{absgenergycondineq}
    Suppose that $\mathsf{E}(A, B) \geq c |A|^2|B|$. Then $E_{2^{k + 1}}(A) \geq \frac{c^{2^{k}}}{|B|}|A|^{2^{k + 1}}$ for every $k \geq 1$. In particular, $\mathsf{E}_{2r}(A) \geq (c/2)^{r} |A|^{2r}$ for some $r \leq \log_2 (2|B|)$.
\end{proposition}

We denote the difference convolution by $f \circ g$, which is defined by $f \circ g(x) = \sum_{y \in G} f(x + y)g(y)$.

\begin{proof}
    Suppose first that $\mathsf{E}(A, B) \geq c |A|^2|B|$. In terms of convolutions, we have 
    \begin{equation}c |A|^2|B| \leq \mathsf{E}(A, B) = \sum_{x \in G} \id_A \ast \id_B(x)^2 = \sum_{x \in G} (\id_A \circ \id_A) \ast \id_B(x) \id_B(x).\label{energytoconveqn}\end{equation}

    Define functions $f_k : G\to \mathbb{Z}$ recursively as follows. Set $f_1 = \id_A \circ \id_A$ and $f_{k+1} = f_k \circ f_k$ for $k \geq 1$. By induction on $k$, we claim that
    \[\sum_{x \in G} f_k \ast \id_B(x) \id_B(x) \geq c^{2^{k-1}} |A|^{2^k}|B|.\]

    The base case is inequality~\eqref{energytoconveqn}. To prove the induction step, by the Cauchy-Schwarz inequality, we have
    \begin{align*}\Big(c^{2^{k-1}} |A|^{2^k}|B|\Big)^2 \leq &\Big(\sum_{x \in G} f_k \ast \id_B(x) \id_B(x)\Big)^2 \leq \Big(\sum_{x \in G} f_k \ast \id_B(x)^2 \Big) \Big(\sum_{x \in G} \id_B(x)^2 \Big)\\
    = & \Big(\sum_{x, y, z \in G} f_k(y) \id_B(x - y)f_k(z) \id_B(x - z)\Big) \,|B|\\
    = & \Big(\sum_{x, y, z \in G} f_k(y) f_k(z) \id_B(x)\id_B(x + y - z)\Big) \,|B|\\
    = & \Big(\sum_{w \in G} (f_k \circ f_k) \ast \id_B(w)\id_B(w)\Big) \,|B|,
    \end{align*}
    so 
    \[c^{2^{k}} |A|^{2^{k + 1}}|B| \leq \sum_{w \in G} (f_k \circ f_k) \ast \id_B(w)\id_B(w) = \sum_{x \in G} f_{k + 1} \ast \id_B(x) \id_B(x),\]
    as claimed. Another application of the Cauchy-Schwarz inequality implies that
    \begin{align*}c^{2^{k}} |A|^{2^{k + 1}}|B|^2 \leq & \Big(\sum_{x \in G} f_k \ast \id_B(x) \id_B(x)\Big)^2 = \Big(\sum_{x \in G} f_k(x) \id_B \circ \id_B(x)\Big)^2 \\
    \leq &\Big(\sum_{x \in G} f_k(x)^2\Big) \Big(\sum_{x \in G} \id_B \circ \id_B(x)^2\Big) \leq |B|^3 \Big(\sum_{x \in G} f_k(x)^2\Big).\end{align*}

    Note that $E_{2^{k + 1}}(A) = \sum_{x \in G} f_k(x)^2$. It follows that $E_{2^{k + 1}}(A) \geq \frac{c^{2^{k}}}{|B|}|A|^{2^{k + 1}}$.
\end{proof}

\begin{proof}[Proof of Proposition~\ref{denseHTprop}]\textbf{Construction of random variables.} Let $S = \{x \in G: \id_A^{(r)}(x) \geq (c/2)^r|A|^{r-1}$. Note that $\sum_{x \in G} \id_A^{(r)}(x) = |A|^r$. Thus,
\[\sum_{x \notin S} \id_A^{(r)}(x)^2 \leq \sum_{x \in G} \id_A^{(r)}(x)\, (c/2)^r|A|^{r-1} \leq \frac{1}{2}\mathsf{E}_{2r}(A).\]
Hence
\[\sum_{x \in S} \id_A^{(r)}(x)^2 \geq \frac{c^r}{2}|A|^{2r-1}.\]

Let us define $A$-random variables $X_1, \dots, X_r$ by taking $(X_1, \dots, X_r)$ uniformly at random from the set $\{x_{[r]} \in A^r: x_1 + \dots + x_r \in S\}$.

\begin{claim}
    We have $\sum_{i \in [r]} H[X_i] - H[X_{[r]}] \leq r \log (2c^{-1})$ and $H\Big[\sum X_{[r]}\Big]  \leq \log |A| + 2r \log (2c^{-1})$.
\end{claim}

\begin{proof}
    Let $M$ be the number of $r$-tuples $x_{[r]} \in A^r$ such that $x_1 + \dots + x_r \in S$. Thus 
    \[M = \sum_{x \in S} \id_A^{(r)}(x) \geq \frac{1}{|A|^{r-1}}\sum_{x \in S} \id_A^{(r)}(x)^2 \geq (c/2)^r|A|^{r}.\]
    Note that $H[X_{[r]}] = \log M$. On the other hand, $X_1, \dots, X_r \in A$ so $H[X_1], \dots, H[X_r] \leq \log |A|$. Thus
    \[\sum_{i \in [r]} H[X_i] - H[X_{[r]}] \leq \log \frac{|A|^r}{M} \leq r \log (2c^{-1}).\]
    By definition, we have $X_1 + \dots + X_r \in S$ so $H\Big[\sum X_{[r]} \Big] \leq \log |S|$. We have
    \[|S| \Big((c/2)^r|A|^{r-1}\Big)^2 \leq \sum_{x \in S} \id_A^{(r)}(x)^2 \leq |A|^{r-1} \sum_{x \in S} \id_A^{(r)}(x) \leq |A|^{2r-1},\]
    so $|S| \leq (c/2)^{-2r}|A|$. It follows that 
    \[H\Big[\sum X_{[r]} \Big] \leq \log |A| + 2r \log (2c^{-1}).\qedhere\]
\end{proof}

\noindent\textbf{Obtaining almost-independent pair.} Apply Proposition~\ref{prop:independencetoasymmetricbsg} to find random variables $X \in A$ and $Y \in G$ and a positive quantity $m \leq O(\log (2c^{-1}))$ such that $H[Y] \leq r \log |A|$ and
\[2 \log |A| - (H[X + Y] - H[X]) \geq 2H[X] - (H[X + Y] - H[X])\geq 2 \log |A| - m,\]
implying $H[X + Y] - H[Y] \leq m$, and
\[I[X : Y] \leq m.\]
Additionally, we have that
\begin{align*}H[X + Y] - H[X] \geq & H[X + Y] - H[X, Y] - I[X : Y] + H[Y] \\
= &H[X + Y] - H[X + Y, Y] + H[Y]  - I[X : Y] \geq - I[X : Y] \geq -m,\end{align*}
so 
\[2H[X] + m \geq 2H[X] - (H[X + Y] - H[X])\geq 2 \log |A| - m,\]
giving $H[X] \geq \log |A| -m$.\\

\noindent\textbf{Using entropic growth results.} Let $s$ be a power of two. Let $X_1, \dots, X_{s}$ be independent trials of $X$ conditional on $Y$. By Corollary~\ref{cor:bsgprocedure}, we have
\[H[X_1 + \dots + X_s] \leq H[X_1 + \dots + X_s|Y] + H[Y] = H[X_1 + \dots + X_{s} + Y|Y] + H[Y] \leq 2H[Y] + 2s\log_2(s)\,m.\]

By Theorem~\ref{thm:czcorollary} with $\eta = 1$, we have $H[\pi_V(X)] \leq 8 \log_2(s) m$ for a subspace $V \leq G$ of dimension 
\[\dim V \leq s^{O(\log \log s)} H[X] \leq s^{O(\log \log s)} \log |A|.\]

\noindent\textbf{Getting the combinatorial conclusion.} We have
\[H[X | \pi_V(X)] = H[X] - H[\pi_V(X)] \geq \log |A| - m(8 \log_2(s) + 1).\]
On the other hand,
\[H[X | \pi_V(X)] = \sum_{t + V \in G/V} \mathbb{P}(\pi_V(X) = t + V) H[X | \pi_V(X) = t + V],\]
so by averaging, there exists $t + V \in G/V$ such that $\pi_V(X)$ attains value $t + V$ and $ H[X | \pi_V(X) = t + V]  \geq \log |A| - m(8 \log_2(s) + 1)$. But, the random variable $(X | \pi_V(X) = t + V)$ takes values in the coset $t + V$ and also in the set $A$, so it follows that 
\[\log |A \cap (t + V)| \geq \log |A| - m(8 \log_2(s) + 1).\]

Recalling that $m \leq O(\log (2c^{-1}))$ and that $s = O(r \log |A|)$, the conclusion follows.
\end{proof}

\begin{proof}[Proof of Theorem~\ref{absgvariant}] Apply Proposition~\ref{absgenergycondineq} with $r \leq \log_2 (2|B|)$ and then Proposition~\ref{denseHTprop} to finish the proof.\end{proof}

% \appendix

% %\renewcommand{\thesection}{Appendix \Alph{section}}
% \titleformat{\section}[hang]{\scshape\large\bfseries\filcenter}{Appendix \thesection.}{4pt}{}

% \section{Asymmetric Balog–Szemer\'edi–Gowers theorem and higher energies}

% In this short appendix, 

\end{document}